\pdfoutput=1
\documentclass[11pt,a4paper]{article}
\usepackage[T1]{fontenc}
\usepackage[utf8]{inputenc}
\usepackage{lmodern}
\usepackage[a4paper,left=2.9cm,right=2.9cm,top=2.8cm,bottom=3.0cm]{geometry}
\usepackage{amsmath,amssymb,amsthm,mathtools}
\usepackage{enumitem}
\usepackage{booktabs}
\usepackage{tikz-cd}
\usepackage{microtype}
\usepackage[colorlinks=true,linkcolor=black,citecolor=black,urlcolor=black]{hyperref}

\setlist{itemsep=1pt,topsep=3pt,parsep=1pt}
\setlist[enumerate,1]{label=\textup{(\alph*)}}
\numberwithin{equation}{section}
\theoremstyle{plain}
\newtheorem{theorem}{Theorem}[section]
\newtheorem{proposition}[theorem]{Proposition}
\newtheorem{lemma}[theorem]{Lemma}
\newtheorem{corollary}[theorem]{Corollary}

\newtheorem{fact}[theorem]{Fact}

\newtheorem*{theoremA}{Theorem A}
\newtheorem*{theoremB}{Theorem B}
\newtheorem*{theoremC}{Theorem C}
\theoremstyle{definition}
\newtheorem{definition}[theorem]{Definition}
\newtheorem{example}[theorem]{Example}
\newtheorem{question}[theorem]{Question}
\theoremstyle{remark}
\newtheorem{remark}[theorem]{Remark}

\newcommand{\Z}{\mathbb{Z}}
\newcommand{\Q}{\mathbb{Q}}
\newcommand{\R}{\mathbb{R}}
\newcommand{\C}{\mathbb{C}}
\newcommand{\F}{\mathbb{F}}

\newcommand{\CP}{\mathbb{CP}}
\newcommand{\CPb}{\overline{\mathbb{CP}}{}^2}
\newcommand{\RP}{\mathbb{RP}}
\newcommand{\Pq}{\mathcal{P}}
\newcommand{\ee}{\mathbf{e}}
\newcommand{\jac}[2]{\Bigl(\tfrac{#1}{#2}\Bigr)}
\newcommand{\Xt}{\widetilde{X}}
\newcommand{\Lt}{\widetilde{L}}
\newcommand{\tb}{\bar t}
\newcommand{\eps}{\varepsilon}

\newcommand{\Zodd}{Z^{\mathrm{odd}}}
\newcommand{\Godd}{G^{\mathrm{odd}}}
\DeclareMathOperator{\Tors}{Tors}
\DeclareMathOperator{\Hom}{Hom}
\DeclareMathOperator{\Ext}{Ext}
\DeclareMathOperator{\Tor}{Tor}
\DeclareMathOperator{\im}{im}

\DeclareMathOperator{\red}{red}
\DeclareMathOperator{\hgt}{ht}
\DeclareMathOperator{\Br}{Br}

\DeclareMathOperator{\ad}{ad}

\DeclareMathOperator{\Sq}{Sq}

\DeclareMathOperator{\Spin}{Spin}

\newcommand{\xr}[2]{#1.#2}

\begin{document}

\title{Torsion, quadratic refinements and covers in four-dimensional gauge theory I:\\[3pt]
The topological sector at every discrete theta angle}
\author{Louis Hugo Brewis}
\date{December 2026}
\maketitle

\begin{abstract}
Let $X$ be a closed oriented four-manifold, $T=\Tors H^2(X;\Z)$ and $N\ge2$. Gauge theories with
gauge group $SU(N)/\Z_N$ on $X$ have sectors labelled by the 't~Hooft flux $B\in H^2(X;\Z_N)$ and,
for $N$ even, come in versions labelled by a discrete theta angle $p\in\Z_{2N}$, which weights the
sector $B$ by $\exp(2\pi i\,p\,\Pq(B)/2N)$, where $\Pq$ is the Pontryagin square. The normalised
sum of these weights is the partition function $Z_{N,p}(X)$ of a finite two-form gauge theory, the
\emph{topological sector}. We prove a closed formula at every label on every $X$:
\[
Z_{N,p}(X)=\eps_X(N,p)\;N^{1-b_1}\;\bigl|T/\gcd(p,N)T\bigr|\;G_L(p),
\]
where $G_L(p)$ is an explicit Gauss sum of the intersection lattice and $\eps_X(N,p)\in\{0,1\}$
vanishes exactly when $p$ and $N$ have the same $2$-adic valuation and $X$ admits no Spin-$\Z_N$
structure. For simply connected $X$ with torsion-free cohomology the formula is due to Apte,
C\'ordova and Lam, and the structure of the answer was predicted by Hsin, Lam and Seiberg; the new
points are the proof for arbitrary torsion and fundamental group, the torsion prefactor, and the
evaluation of the twist. The proof uses the classical naturality of the Pontryagin square in the
coefficient group: as a matter of algebra, the filtration of $H^2(X;\Z_N)$ by the torsion classes
does not determine the cup pairing on the classes with non-zero Bockstein, and an algebraic
example shows that the answer depends on it. The analogous formula for odd $N$ is proved as well. As a consequence the topological
sector, over all $N$ and $p$, determines and is determined by
$(b_1,b_2,\sigma\bmod8,T,\hgt(X))$, where the
$2$-adic height $\hgt(X)$ is the least $k$ such that $w_2(X)$ is the reduction of a torsion class
of order dividing $2^k$; every value of the height occurs, and there are manifolds that differ
only in it. Along the way we classify the mod-$2$ Pontryagin square marked by the torsion classes
and compare $U(2)$-liftability with the parity of $p_1$. All statements are illustrated by
examples worked by hand (the Enriques surface, $S^1\times L(n,q)$, the rational homology spheres
$X_k$) and checked by an independent cochain-level computation.
\end{abstract}

\tableofcontents

\section{Introduction}\label{sec:intro}

\subsection{The question and the main result}

Gauge theories with gauge group $SU(N)/\Z_N$ on a closed four-manifold $X$ have sectors
labelled by the 't~Hooft flux $B\in H^2(X;\Z_N)$ \cite{tH79,tH81}. For $N$ even they come in
several versions, labelled by a discrete theta angle $p\in\Z_{2N}$, which weights the sector
$B$ by
\[
\Theta_p(B)=\exp\bigl(2\pi i\,p\,\Pq(B)/2N\bigr),
\]
where $\Pq\colon H^2(X;\Z_N)\to\Z_{2N}$ is the Pontryagin square
\cite{AST,KS,GKSW}. If $Z_{SU(N)}[X;B]$ denotes the $SU(N)$ theory coupled to a background
$B$ for its $\Z_N$ one-form symmetry, the $(SU(N)/\Z_N)_p$ partition function is
\begin{equation}\label{eq:gauging}
Z_{(SU(N)/\Z_N)_p}(X)=\frac{|H^0(X;\Z_N)|}{|H^1(X;\Z_N)|}\sum_{B\in H^2(X;\Z_N)}\Theta_p(B)\,Z_{SU(N)}[X;B].
\end{equation}
We use \eqref{eq:gauging} as a definition. Everything about the labels is encoded in one
algebraic object, the finite group $H^2(X;\Z_N)$ with its cup pairing and its quadratic
refinement $\Pq$. On a simply connected manifold this is the intersection lattice reduced
mod $N$. This paper is about what happens when $H^2(X;\Z)$ has torsion; how the structure
behaves when $X$ is replaced by a cover is the subject of Paper~III \cite{BrIII}.

\medskip
\noindent\textbf{The topological sector.} Replacing every $Z_{SU(N)}[X;B]$ in
\eqref{eq:gauging} by $1$ gives
\begin{equation}\label{eq:ZNp-intro}
Z_{N,p}(X)=\frac{N}{|H^1(X;\Z_N)|}\sum_{B\in H^2(X;\Z_N)}\exp\bigl(2\pi i\,p\,\Pq(B)/2N\bigr),
\end{equation}
the partition function of the $\Z_N$ two-form gauge theory with label $p$, i.e.\ of the theory
obtained by gauging the $\Z_N$ one-form symmetry of the trivial theory
\cite{KT,GKSW}. We call it the \emph{topological sector}. It is a finite sum, and it is
\emph{not} the partition function of interacting $PSU(N)$ Yang--Mills theory. Its relation to
an interacting theory is made precise only on the lattice (Paper~IV \cite{BrIV}).

Throughout, $T=\Tors H^2(X;\Z)$, $L=H^2(X;\Z)/T$ is the intersection lattice, $b_i$ are the
Betti numbers, $\sigma$ is the signature, $v_2$ is the $2$-adic valuation, and
$\rho_k\colon H^2(X;\Z)\to H^2(X;\Z_k)$ is reduction mod $k$.

\begin{theoremA}[Theorems \ref{thm:main} and \ref{thm:spinZN}]
Let $X$ be a closed connected oriented four-manifold, $N$ even, $p\in\Z$ and $g=\gcd(p,N)$.
Then
\[
Z_{N,p}(X)=\eps_X(N,p)\;N^{1-b_1}\;|T/gT|\;G_L(p),\qquad
G_L(p)=\sum_{x\in L/NL}e^{\pi i p\,x\cdot x/N}.
\]
Here $\eps_X(N,p)=1$ unless $v_2(p)=v_2(N)$; if $v_2(p)=v_2(N)$, then $\eps_X(N,p)=1$ if
$w_2(X)\in\rho_2(T[N/2])$ and $\eps_X(N,p)=0$ otherwise. The condition
$w_2(X)\in\rho_2(T[N/2])$ holds iff $X$ admits a Spin-$\Z_N$ structure. The lattice sum
$G_L(p)$ is evaluated in Lemma~\ref{lem:latticegauss}; it has absolute value
$(Ng)^{b_2/2}$ or is zero, and it is zero only when $v_2(p)=v_2(N)$ and $L$ is odd.
\end{theoremA}

\begin{theoremB}[Theorem \ref{thm:odd}]
For $N$ odd the analogous sum with the cup square in place of $\Pq$ is
$N^{1-b_1}\,|T/gT|\,\Godd_L(a)$ at every level $a$, with $g=\gcd(a,N)$, for arbitrary $T$. It
never vanishes.
\end{theoremB}

\begin{theoremC}[Theorems \ref{thm:complete}, \ref{thm:heights}, Corollary \ref{cor:Y}]
The function $(N,p)\mapsto Z_{N,p}(X)$ determines and is determined by
$(b_1,b_2,\sigma\bmod 8,\,T,\,\hgt(X))$, where the $2$-adic height
$\hgt(X)\in\{0,1,2,\dots\}\cup\{\infty\}$ is the least $k$ with $w_2(X)\in\rho_2(T[2^k])$.
Every value of the height occurs, for finite values already among rational homology spheres
with cyclic fundamental group, and there are manifolds $Y_1,Y_2$ with the same fundamental
group that agree in all the other data and in $Z_{N,p}$ for all $(N,p)$ with
$v_2(p)\ne v_2(N)$, but have $Z_{4,4}(Y_1)=0\ne Z_{4,4}(Y_2)$.
\end{theoremC}

The proof of Theorem~A has two parts. The first is algebra: the reductions of the torsion
classes form a submodule $R_N=\rho_N(T)\subseteq H^2(X;\Z_N)$ on which $\Pq$ vanishes and
which is a Lagrangian of the orthogonal complement of the free part. For $N=2$ this
filtration is used by Taylor \cite{Taylor}, who attributes the underlying observation to
Massey; it reduces the sum to the classes $x$ with $p\,\beta_Nx=0$
(Lemma~\ref{lem:reduction}). The second part is not algebra. The filtration determines the cup
pairing only between its layers: as a matter of algebra, the self-pairing of the classes with
non-zero Bockstein is not determined by the lattice, the torsion group and the linking form,
and the Gauss sum depends on it (Proposition~\ref{prop:abstract}). On a four-manifold only one
of the algebraic possibilities occurs (Proposition~\ref{prop:complement}), and this is what has
to be proved. Once the pairing is known, the axioms of a
quadratic refinement determine the sum (Lemma~\ref{lem:translate}). The missing values are
supplied by the naturality of the Pontryagin square in the coefficient group
(Lemma~\ref{lem:natural}), which goes back to Whitehead \cite{Whitehead}, together with Wu's
formula. With these two inputs the evaluation is short.

\subsection{Relation to earlier work}\label{sec:prior}

We say precisely what is known, since the main theorem lies close to several results in the
literature.

\begin{itemize}
\item \emph{Quadratic refinements.} $\Z_4$-valued refinements of symmetric forms over $\F_2$
are classified by Brown \cite{Brown}; see also Kirby--Taylor \cite{KirbyTaylor}. Morita's
theorem identifies the Brown invariant of the Pontryagin square with $\sigma \bmod 8$
\cite{Morita}; see also \cite{BM}. The filtration $0\subset R\subset R^\perp\subset
H^2(X;\Z_2)$ with $R^\perp/R\cong L/2L$ and $\Pq|_R=0$ is used by Taylor
\cite[Sec.~3]{Taylor} to reprove Morita's theorem; Taylor attributes the identification of
$R^\perp/R$ to Massey. Gauss sums of possibly degenerate
quadratic functions on finite abelian groups are treated in \cite{Taylor,DM,Turaev,Deloup}.
The restriction of such a function to the radical of its polarisation is always a character,
and the sum vanishes unless this character is trivial \cite[Thm.~1.13]{Taylor}.

\item \emph{The two-form gauge theory.} Kapustin and Thorngren \cite{KT} compute the
partition function at $p=0$ and for non-degenerate quadratic functions; a canonical form for
the more general $2$-group gauge theories in four dimensions is derived by Thorngren
\cite{Thorngren}. Gaiotto, Kapustin,
Seiberg and Willett \cite{GKSW} observe that at label $p$ only $\Z_{\gcd(p,N)}$ symmetries
remain. Hsin, Lam and Seiberg \cite[App.~E]{HLS} argue that the theory at label $p$ is, on
spin manifolds and up to a geometric counterterm, a $\Z_L$ gauge theory with
$L=\gcd(p,N)$, and that on non-spin manifolds this $\Z_L$ theory is twisted by a coupling
$\pi\int w_2\cup B$ exactly when $N/L$ and $p/L$ are both odd. This is the physical content
of the factor $\eps_X(N,p)$ of Theorem~A: Proposition~\ref{prop:twist} shows that $\eps$ is
the normalised partition function of that coupling, and that the condition for a
Spin-$\Z_N$ structure is the condition $\delta a=\tfrac N2 w_2$ for a twisted $\Z_N$ gauge
field found there. Apte, C\'ordova and Lam \cite[App.~A, B]{ACL} evaluate the sum
\eqref{eq:ZNp-intro}, with a background field, at every $p$ on simply connected manifolds,
whose cohomology is torsion free; their formula, which is normalised differently from
\eqref{eq:ZNp-intro}, contains the Gauss sums of the intersection form, and it is supported on the backgrounds that are congruent modulo $\gcd(p,N)$ to a
multiple of the Wu class, which for vanishing background gives the vanishing on non-spin
manifolds. So for $T=0$ and $\pi_1=1$ Theorem~A is not new. The
Pontryagin square on $L(r,1)\times S^1$ is computed by Duan, Jia and Lee
\cite[Sec.~3.3]{DJL}. The role
of the discrete theta angle on non-spin manifolds is discussed in \cite{AST,ARS,HLS}.

\item \emph{Spin-$\Z_N$ structures} appear in the anomaly literature \cite{TY,GEM}, and the
structure group $(\Z_N\times\Spin(4))/\Z_2$ is used in \cite[App.~E]{HLS} for the label $p=N$;
the obstruction is standard obstruction theory.

\item \emph{Four-manifolds.} For finite fundamental group, Hambleton and Kreck sort
four-manifolds into $w_2$-types \cite{HK88,HKcorr,HK93}. For finite cyclic $\pi_1$ the height is
determined by the type, and the rational homology spheres of
Section~\ref{sec:heights} are known manifolds (Remark~\ref{rem:HK}).

\end{itemize}

\noindent\textbf{What is new.} The reduction of the theory at label $p$ to a
$\Z_{\gcd(p,N)}$ theory, its $w_2$-twist and the exceptional parity are in
\cite{KT,GKSW,HLS}, and for simply connected manifolds the evaluation is in \cite{ACL}; the
factor $|T/gT|$ is what the count of $\Z_g$-valued fields suggests. Relative to these works
the contributions of this paper are: a proof of the evaluation on
every closed oriented four-manifold, in particular with $2$-primary torsion and arbitrary
fundamental group, where the case of $2$-primary torsion needs an
input beyond the filtration by torsion classes, namely the cup pairing on the classes with
non-zero Bockstein, which the classical coefficient naturality of the Pontryagin square
supplies; the identification of the $w_2$-twist
with the existence of a Spin-$\Z_N$ structure, for every even $N$; and, as the main new
point, the converse of Theorem~C, the exact list of invariants that the topological sector
determines, together with the manifolds of every height and the examples that are
distinguished only at degenerate levels. The literature search behind these statements
consisted of full-text searches of the arXiv and citation chasing from the works above;
the claims are made to the best of the author's knowledge.

\subsection{Further results}

\medskip\noindent\textbf{The marked form and lifting (Section~\ref{ch:torsion}).} The triple
$(H^2(X;\Z_2),\Pq,R)$ is classified up to isometry (Theorem~\ref{thm:marked}): the
refinement alone forgets the torsion, the marked form remembers it
(Corollary~\ref{cor:forget}). A $PSU(N)$-bundle lifts to $U(N)$ iff its flux is orthogonal
to $R_N$; for $N=2$ we determine exactly when this agrees with ``$p_1$ even'' and count the
exceptions (Theorem~\ref{thm:U2}).

\subsection{The series}\label{sec:series}

This paper is part of a series of four under the common title \emph{Torsion, quadratic
refinements and covers in four-dimensional gauge theory}. All four papers study one object, the finite group $H^2(X;\Z_N)$ with its cup pairing, its
Pontryagin square and the submodule of reduced torsion classes.

\begin{itemize}
\item \textbf{Paper I} \cite{BrI}: the torsion form, lifting to $U(N)$, and the evaluation of the
topological sector $Z_{N,p}(X)$ at every level (Theorems A, B, C below).
\item \textbf{Paper II} \cite{BrII}: the Pontryagin square in a Kirby diagram, the identification
of $Z_{N,p}$ with the Crane--Yetter invariant of the pointed category $\mathcal C(\Z_N,q_p)$, the
factorisation conjecture of B\"arenz and Barrett for these categories, and the gauge theories
in the other cohomological degrees, including torsion background fields (Theorems D, E).
\item \textbf{Paper III} \cite{BrIII}: the instantons on the Enriques surface in the flux
sectors that do not lift to $U(2)$ (Theorem F), with the behaviour of flux sectors and of
instantons along covers on which the result rests, and optimal killing degrees on the
four-torus.
\item \textbf{Paper IV} \cite{BrIV}: lattice Yang--Mills theory with flux and discrete theta
angle on an arbitrary triangulated four-manifold and its limits (Theorem G), with the
description of the global forms as lifted Lagrangians of a Heisenberg group, and flux sectors
that extend over fillings.
\end{itemize}

Each paper is self-contained up to statements quoted from the others, which are recalled where
they are used. A reference such as Theorem~I.4.8 is to Theorem~4.8 of Paper~I, and similarly
for II, III, IV. The main theorems of the series are lettered consecutively: A, B, C in
Paper~I, D, E in Paper~II, F in Paper~III and G in Paper~IV.

\subsection{Outline}

Section~\ref{ch:background} collects the background: cohomology with torsion, the Pontryagin
square and its naturality, Brown's classification of $\Z_4$-valued refinements, Gauss sums of
lattices at every level, bundles and fluxes, and facts about covers. Section~\ref{ch:torsion}
studies $(H^2(X;\Z_N),b_N,\Pq)$ in the presence of torsion: the torsion Lagrangian, the marked
classification for $N=2$, the Gauss sums at the invertible levels, and lifting to $U(N)$.
Section~\ref{ch:sector} contains the main results: the reduction to the classes with
$p\,\beta_Nx=0$, the proof of Theorem~A, Spin-$\Z_N$ structures and the height, odd $N$, what the
topological sector detects, four-manifolds of every height, connected sums and products with a
circle, and the worked examples together with an independent cochain-level check.
Section~\ref{sec:openI} lists open problems. Appendix~\ref{app:checks} describes the computer
checks.

\subsection{Conventions}\label{sec:conv}

Manifolds are smooth; unless said otherwise $X$ is a closed, connected, oriented
four-manifold. $\Z_n=\Z/n\Z$ (never the $n$-adic integers), $\ee(t)=e^{2\pi i t}$, and
$[S]\in\{0,1\}$ is the truth value of a statement $S$. For integers $p,N$ with $N\ge1$ we
put $\gcd(0,N)=N$. For an abelian group $A$, $A[n]=\{a: na=0\}$; for finite $A$,
$|A[n]|=|A/nA|$. We fix
\[
T=\Tors H^2(X;\Z),\quad T'=\Tors H^3(X;\Z)\cong T,\quad L=H^2(X;\Z)/T,
\]
\[
b=b_2(X),\qquad r=\dim_{\F_2}T/2T,
\]
\[
H_N=H^2(X;\Z_N),\quad H=H_2,\quad h=\dim_{\F_2}H=b+2r,\quad R_N=\rho_N(T),\quad R=R_2.
\]
$b_N(x,y)=\langle x\cup y,[X]\rangle\in\Z_N$ is the cup pairing on $H_N$ (the letter $b$
also denotes $b_2(X)$; the meaning is clear from the context), $w=w_2(X)$, and
$\red\colon H^2(X;\Z_N)\to H^2(X;\Z_{N_1})$ is reduction for $N_1\mid N$ (written $\red_2$
if $N_1=2$). For a subset $S$ of a module with a symmetric pairing, $S^\perp$ is its
annihilator; $S$ is a \emph{Lagrangian} if $S^\perp=S$. $\jac an$ is the Jacobi symbol for
odd $n\ge1$, with $\jac a1=1$; whenever it occurs, its arguments are coprime. A \emph{cover}
is a connected covering map, finite unless said otherwise. ``Dimension'' of a moduli space
means expected dimension unless regularity is stated.

Parts of this series grew out of the author's preprint series \emph{Towers, torsion and
monodromy in gauge theory}. Computer checks are described in Appendix~\ref{app:checks}.

\section{Background}\label{ch:background}

This section fixes notation and collects the known results that are used. Nothing in it is
new. Statements called \emph{Fact} are quoted with references. Two short lemmas are proved
because the main theorem depends on their exact form: the linking formula
(Lemma~\ref{lem:linking}) and the naturality of the Pontryagin square in the coefficients
(Lemma~\ref{lem:natural}); and the lattice Gauss sums are evaluated at all levels
(Lemma~\ref{lem:latticegauss}).

\subsection{Cohomology of a four-manifold with torsion}

For $N\ge2$ let $\beta_N\colon H^k(Y;\Z_N)\to H^{k+1}(Y;\Z)$ be the Bockstein homomorphism of
$0\to\Z\xrightarrow{N}\Z\to\Z_N\to0$, and $\delta\colon H^k(Y;\Q/\Z)\to H^{k+1}(Y;\Z)$ that of
$0\to\Z\to\Q\to\Q/\Z\to0$.

\begin{fact}[\cite{Hatcher,MS}]\label{fact:basic}
Let $X$ be a closed connected oriented four-manifold and $N\ge2$.
\begin{enumerate}
\item The sequence $H^2(X;\Z)\xrightarrow{N}H^2(X;\Z)\xrightarrow{\rho_N}H^2(X;\Z_N)
\xrightarrow{\beta_N}H^3(X;\Z)\xrightarrow{N}H^3(X;\Z)$ is exact. So
$\ker\rho_N=N\,H^2(X;\Z)$, $\ker\beta_N=\im\rho_N$, and $\beta_N$ maps $H_N$ onto $T'[N]$.
On $H^1(X;\Z_2)$, $\rho_2\beta_2=\Sq^1$ and $\Sq^1u=u\cup u$.
\item The cup pairing $b_N$ on $H_N$ is perfect, and the intersection form on $L$ is
unimodular.
\item $T'=\Tors H^3(X;\Z)\cong\Tors H_1(X;\Z)\cong T$, and $H^1(X;\Z)$ is free of rank $b_1$.
\item $|H^1(X;\Z_N)|=N^{b_1}|T/NT|$ and $|H^2(X;\Z_N)|=N^{b_2}|T/NT|^2$.
\item $\chi(X)=2-2b_1+b_2$.
\item \textup{(Wu)} $x\cup x=w_2(X)\cup x$ for all $x\in H^2(X;\Z_2)$.
\item \textup{(Linking pairing)} For $a\in T$ and $c\in T'$ choose $\gamma\in H^2(X;\Q/\Z)$ with
$\delta\gamma=c$ and put $\lambda(a,c)=\langle a\cup\gamma,[X]\rangle\in\Q/\Z$. This is well
defined, and $\lambda\colon T\times T'\to\Q/\Z$ is perfect.
\end{enumerate}
\end{fact}

\begin{lemma}[linking formula]\label{lem:linking}
For $a\in T$ and $x\in H^2(X;\Z_m)$, $\lambda(a,\beta_mx)=\frac1m\langle\rho_m(a)\cup
x,[X]\rangle$ in $\frac1m\Z/\Z$.
\end{lemma}

\begin{proof}
Let $\iota\colon\Z_m\to\Q/\Z$, $\iota(1)=\frac1m$. The coefficient sequence
$0\to\Z\xrightarrow{m}\Z\to\Z_m\to0$ maps to $0\to\Z\to\Q\to\Q/\Z\to0$ by the identity,
$n\mapsto n/m$ and $\iota$, so $\delta(\iota_*x)=\beta_mx$ by naturality of connecting
homomorphisms. Hence $\gamma=\iota_*x$ is admissible in Fact~\ref{fact:basic}(g), and
$a\cup\iota_*x=\iota_*(\rho_m(a)\cup x)$ because the pairing $\Z\otimes\Q/\Z\to\Q/\Z$
restricted to $\Z\otimes\Z_m$ factors through $\rho_m\otimes1$.
\end{proof}

\noindent In diagram form, the proof is the commutativity of the ladder of coefficient
sequences and of the square of connecting homomorphisms that it induces:
\[
\begin{tikzcd}[column sep=2em]
0\arrow[r] & \Z\arrow[r,"m"]\arrow[d,equal] & \Z\arrow[r]\arrow[d,"1/m"] & \Z_m\arrow[r]\arrow[d,"\iota"] & 0\\
0\arrow[r] & \Z\arrow[r] & \Q\arrow[r] & \Q/\Z\arrow[r] & 0
\end{tikzcd}
\qquad
\begin{tikzcd}[column sep=2em]
H^2(X;\Z_m)\arrow[r,"\beta_m"]\arrow[d,"\iota_*"'] & H^3(X;\Z)\arrow[d,equal]\\
H^2(X;\Q/\Z)\arrow[r,"\delta"] & H^3(X;\Z)
\end{tikzcd}
\]

\begin{example}[the linking formula on the Enriques surface]\label{ex:linkenriques}
For the Enriques surface (Fact~\ref{fact:enriques}) $T=\{0,K_X\}$ and $T'\cong\Z_2$. Take
$m=2$, $a=K_X$ and $x\in H^2(X;\Z_2)$. \emph{Step 1.} $\rho_2(K_X)=w_2(X)$, so the lemma
reads $\lambda(K_X,\beta_2x)=\frac12\langle w_2(X)\cup x,[X]\rangle\in\frac12\Z/\Z$.
\emph{Step 2.} $\lambda$ is perfect on $\Z_2\times\Z_2$, so $\lambda(K_X,c)=\frac12$ for the
generator $c$ of $T'$; hence $\beta_2x=c$ iff $\langle w_2(X)\cup x,[X]\rangle=1$ and
$\beta_2x=0$ otherwise. \emph{Step 3.} The linear form $x\mapsto\langle w_2(X)\cup
x,[X]\rangle$ on the $12$-dimensional space $H^2(X;\Z_2)$ is non-zero, so its kernel has
$2^{11}=2048$ elements: exactly half of the $4096$ classes have $\beta_2x=0$, i.e.\ are
reductions of integral classes. This is the count of Corollary~\ref{cor:enriquesU2}.
\end{example}

\subsection{The Pontryagin square}

Steenrod's cup-one product $\cup_1\colon C^p(Y)\times C^q(Y)\to C^{p+q-1}(Y)$ on integral
cochains is a natural chain homotopy between $u\cup v$ and $\pm v\cup u$ \cite{Steenrod,MT}.

\begin{fact}[Pontryagin square \cite{Whitehead,Steenrod,MT}; see also \cite{KT,GKSW}]\label{fact:pont}
Let $N$ be even and $x\in H^2(Y;\Z_N)$. Let $u\in C^2(Y;\Z)$ be an integral cochain whose
reduction mod $N$ is a cocycle representing $x$, so that $\delta u\in N\,C^3(Y;\Z)$. Then
\[
Q(u)=u\cup u+u\cup_1\delta u
\]
is a cocycle modulo $2N$, and its class $\Pq(x)=\Pq_N(x)\in H^4(Y;\Z_{2N})$ depends only on
$x$. The resulting map $\Pq\colon H^2(Y;\Z_N)\to H^4(Y;\Z_{2N})$ satisfies:
\begin{enumerate}[label=\textup{(P\arabic*)}]
\item $\Pq(\rho_N\hat x)=\hat x\cup\hat x \bmod 2N$ for $\hat x\in H^2(Y;\Z)$;
\item $\Pq(x+y)=\Pq(x)+\Pq(y)+2\,(x\cup y)$, where $2\colon H^4(Y;\Z_N)\to H^4(Y;\Z_{2N})$;
\item $\Pq(x)\equiv x\cup x \pmod N$;
\item $\Pq(kx)=k^2\Pq(x)$ for $k\in\Z$, and $\Pq(f^*x)=f^*\Pq(x)$ for every map $f$.
\end{enumerate}
The same holds for the simplicial cochains of an ordered simplicial complex.
\end{fact}

On a closed oriented four-manifold we identify $H^4(X;\Z_{2N})=\Z_{2N}$ and regard $\Pq$ as a
function $H_N\to\Z_{2N}$; by (P2) and (P3) it is a quadratic refinement of the cup pairing
$b_N$. For $N=2$, (P3) and Wu's formula give $\Pq(x)\equiv b(x,w)\pmod2$.

\begin{lemma}[coefficient naturality]\label{lem:natural}
Let $N$ be even, $N_1\mid N$, and $\red\colon H^2(X;\Z_N)\to H^2(X;\Z_{N_1})$ the reduction.
For $x\in H_N$:
\begin{enumerate}
\item if $N_1$ is even, $\Pq_N(x)\equiv\Pq_{N_1}(\red x)\pmod{2N_1}$;
\item for every $N_1\mid N$, $\Pq_N(x)\equiv\langle\red x\cup\red x,[X]\rangle\pmod{N_1}$;
\item $\Pq_N(x)\equiv\langle w_2(X)\cup\red_2x,[X]\rangle\pmod2$.
\end{enumerate}
\end{lemma}

\begin{proof}
Let $u$ be an integral lift of a cocycle representative of $x$, so $\delta u=Ny$.
(a) Since $N_1\mid N$, $\delta u\in N_1C^3$, so $u$ is also an integral lift of a cocycle
representative of $\red x$, and by Fact~\ref{fact:pont} for $N_1$ the class
$\Pq_{N_1}(\red x)$ is represented by the same cochain $Q(u)$, reduced modulo $2N_1$.
(b) $u\cup_1\delta u=N(u\cup_1y)\equiv0\pmod{N_1}$, so $Q(u)\equiv u\cup u$, which
represents $\red x\cup\red x$. (c) is (b) with $N_1=2$ and Wu's formula.
\end{proof}

Part (a) is classical: it is the instance, for $\Z_N\to\Z_{N_1}$, of the naturality of
Whitehead's quadratic functor $\Gamma$ in the coefficient group, and the behaviour of the
Pontryagin square under change of coefficients is described in \cite{Whitehead}. What is new
in this paper is its use for the degenerate Gauss sums.

\subsection{Quadratic refinements over \texorpdfstring{$\F_2$}{F2}}\label{sec:brown}

Let $(H,b)$ be a finite-dimensional $\F_2$-vector space with a non-degenerate symmetric
bilinear form. A \emph{refinement} is a map $\Pq\colon H\to\Z_4$ with
$\Pq(x+y)=\Pq(x)+\Pq(y)+2b(x,y)$; then $\Pq(x)\equiv b(x,x)\pmod2$. The \emph{characteristic
element} $w\in H$ is defined by $b(x,x)=b(x,w)$; the form is \emph{even} if $w=0$ and
\emph{odd} otherwise. The Gauss sum is $G(\Pq)=\sum_{x\in H}i^{\Pq(x)}$; it is multiplicative
under orthogonal sums $\perp$. The elementary refinements are
\begin{center}
\begin{tabular}{llll}
\toprule
name & Gram matrix & values of $\Pq$ & $G$\\
\midrule
$\langle1\rangle$, $\langle3\rangle$ & $(1)$ & $\Pq(e)=1$, resp.\ $3$ & $1\pm i$\\
$H_0$ & $\bigl(\begin{smallmatrix}0&1\\1&0\end{smallmatrix}\bigr)$ & $\Pq(e)=\Pq(f)=0$, $\Pq(e+f)=2$ & $2$\\
$E_0$ & $\bigl(\begin{smallmatrix}0&1\\1&0\end{smallmatrix}\bigr)$ & $\Pq(e)=\Pq(f)=\Pq(e+f)=2$ & $-2$\\
\bottomrule
\end{tabular}
\end{center}

\begin{fact}[Brown \cite{Brown}; see \cite{KirbyTaylor}]\label{fact:brown}
For every refinement, $G(\Pq)=2^{\dim H/2}e^{2\pi i\Br(\Pq)/8}$ for a well-defined
\emph{Brown invariant} $\Br(\Pq)\in\Z_8$, additive under $\perp$, with $\Br(H_0)=0$,
$\Br(E_0)=4$, $\Br\langle1\rangle=1$, $\Br\langle3\rangle=-1$. Refinements are classified up
to isometry by dimension, parity and Brown invariant. An odd refinement is isometric to
$\langle1\rangle^a\perp\langle3\rangle^c$, with $\Br=a-c$; an even one of dimension $2m$ is
isometric to $H_0^m$ \textup{(}$\Br=0$\textup{)} or to $H_0^{m-1}\perp E_0$
\textup{(}$\Br=4$\textup{)}.
\end{fact}

The Gauss sum formula and the additivity are in \cite{Brown}. The classification follows
from them by an elementary argument, which we indicate. An even refinement takes values in
$2\Z_4$, and $\frac12\Pq$ is a non-degenerate quadratic form over $\F_2$, classified by its
Arf invariant. An odd refinement has a basis that is orthonormal for $b$, because a
non-degenerate symmetric bilinear form over $\F_2$ that is not alternating has one; so it is
$\langle1\rangle^a\perp\langle3\rangle^c$. Finally
$\langle1\rangle^4\cong\langle3\rangle^4$: if $e_1,\dots,e_4$ is orthonormal with
$\Pq(e_i)=1$, the vectors $f_i=\sum_{j\ne i}e_j$ are orthonormal with $\Pq(f_i)=3$. So $a$
matters only modulo $4$, and it is determined modulo $4$ by $a+c$ and by $a-c$ modulo $8$.

\begin{fact}[unimodular lattices mod 2 \cite{MH,Serre}]\label{fact:lattice2}
Let $L$ be a unimodular lattice of rank $b$ and signature $\sigma$. Then
$\Pq_L(\rho x)=x\cdot x\bmod4$ is a refinement of the form mod $2$ on $L/2L$; it has the
parity of $L$, and $\Br(\Pq_L)=\sigma\bmod8$. If $L$ is even, then $8\mid\sigma$ and
$(L/2L,\Pq_L)\cong H_0^{b/2}$. An indefinite odd unimodular lattice is isometric to
$\langle1\rangle^{b_+}\oplus\langle-1\rangle^{b_-}$.
\end{fact}

\subsection{Gauss sums}\label{sec:gauss}

For odd $d\ge1$ and $\gcd(a,d)=1$ let $g(a;d)=\sum_{x\bmod d}\ee(ax^2/d)$, and let
$\eps_d=1$ if $d\equiv1\pmod4$, $\eps_d=i$ if $d\equiv3\pmod4$. For $N$ even and $p$ odd
with $\gcd(p,N)=1$ put
\[
\varphi(p,N)=\frac1{\sqrt N}\sum_{x\bmod N}e^{\pi ipx^2/N}.
\]

\begin{fact}[Gauss; Landsberg--Schaar \cite{BEW}]\label{fact:phi}
\textup{(a)} $g(a;d)=\jac ad\eps_d\sqrt d$. \textup{(b)} For $N$ even and $p\ge1$ odd with
$\gcd(p,N)=1$, $\varphi(p,N)=\jac Np e^{\pi ip/4}$. In particular $|\varphi|=1$ and
$\varphi(1,N)=e^{\pi i/4}$.
\end{fact}

Part (b) follows from Landsberg--Schaar reciprocity, which turns the sum over $\Z_N$ into
$g(-N/2;p)$, and from (a) together with the values of $\jac{-1}p$ and $\jac2p$ modulo $8$.

\begin{lemma}[lattice Gauss sums at all levels]\label{lem:latticegauss}
Let $L$ be a unimodular lattice of rank $b$ and signature $\sigma$, $N$ even, $p\in\Z$,
$g=\gcd(p,N)$, $N_1=N/g$ and $p_1=p/g$. Then
$G_L(p)=\sum_{x\in L/NL}e^{\pi ip\,x\cdot x/N}$ is well defined and equals
\begin{enumerate}
\item $g^bN_1^{b/2}\,\varphi(p_1,N_1)^\sigma=g^bN_1^{b/2}\jac{N_1}{p_1}^{\sigma}e^{\pi ip_1\sigma/4}$
if $N_1$ is even;
\item $g^bN_1^{b/2}\jac{2p_1}{N_1}^{b}\eps_{N_1}^\sigma$ if $N_1$ is odd and $p_1$ is even;
\item $g^bN_1^{b/2}\jac{2p_1}{N_1}^{b}\eps_{N_1}^\sigma\cdot[L\text{ even}]$ if $N_1$ and
$p_1$ are odd.
\end{enumerate}
In \textup{(a)} one may take $p_1>0$ since the sum depends on $p$ modulo $2N$. In particular
$|G_L(p)|=(Ng)^{b/2}$ or $G_L(p)=0$, and $G_L(p)=0$ exactly in case \textup{(c)} with $L$
odd. Cases \textup{(a), (b), (c)} are $v_2(p)<v_2(N)$, $v_2(p)>v_2(N)$ and
$v_2(p)=v_2(N)$.
\end{lemma}

\begin{proof}
The summand is $\ee(p_1x^2/2N_1)$ with $x^2=x\cdot x$. We use repeatedly that a sum
$S(L)=\sum_{x\in L/mL}\ee(c\,x^2/m')$ that is well defined is an isometry invariant and
multiplicative under $\oplus$; since $L\oplus\langle1\rangle\oplus\langle-1\rangle\cong
\langle1\rangle^{b_++1}\oplus\langle-1\rangle^{b_-+1}$ (Fact~\ref{fact:lattice2}),
$S(L)=\gamma_+^{b_+}\gamma_-^{b_-}$ whenever the rank-one sums $\gamma_\pm=S(\langle\pm1\rangle)$
are non-zero, and $\gamma_-=\overline{\gamma_+}$.

\emph{Cases \textup{(a), (b)}: $p_1N_1$ even.} For $y\in L$,
$\ee(p_1(x+N_1y)^2/2N_1)=\ee(p_1x^2/2N_1)\,\ee(p_1x\cdot y)\,\ee(p_1N_1y^2/2)$, and both extra
factors are $1$. So the summand depends on $x$ mod $N_1L$ and $G_L(p)=g^bS(L)$ with
$S(L)=\sum_{L/N_1L}\ee(p_1x^2/2N_1)$. In (a), $\gamma_+=\sqrt{N_1}\,\varphi(p_1,N_1)$, and
Fact~\ref{fact:phi}(b) gives the claim. In (b), $\gamma_+=g(p_1/2;N_1)=
\jac{p_1/2}{N_1}\eps_{N_1}\sqrt{N_1}$ and $\jac{p_1/2}{N_1}=\jac{2p_1}{N_1}$, so
$S(L)=N_1^{b/2}\jac{2p_1}{N_1}^{b_++b_-}\eps_{N_1}^{b_+-b_-}$. For $p=0$ we have $N_1=1$ and
the formula reads $N^b$.

\emph{Case \textup{(c)}.} Now $g$ is even, the summand depends on $x$ mod $2N_1L$, and
$G_L(p)=(g/2)^bS'$ with $S'=\sum_{L/2N_1L}\ee(p_1x^2/2N_1)$. With $v=(1-N_1)/2$ we have
$\frac1{2N_1}=\frac12+\frac v{N_1}$, so
\begin{equation}\label{eq:split}
\ee\Bigl(\frac{p_1a}{2N_1}\Bigr)=(-1)^{p_1a}\,\ee\Bigl(\frac{p_1va}{N_1}\Bigr)\qquad(a\in\Z).
\end{equation}
By the Chinese remainder theorem $L/2N_1L=L/2L\times L/N_1L$, and
\[
S'=\Bigl(\sum_{x\in L/2L}(-1)^{x^2}\Bigr)\Bigl(\sum_{x\in L/N_1L}\ee(p_1vx^2/N_1)\Bigr).
\]
The first
factor is the sum of the character $x\mapsto(-1)^{x\cdot w_L}$, where $w_L$ is a
characteristic vector: it is $2^b$ if $L$ is even and $0$ if $L$ is odd. The second factor
is computed as in (b): it is $N_1^{b/2}\jac{p_1v}{N_1}^b\eps_{N_1}^\sigma$, and
$\jac v{N_1}=\jac2{N_1}$ because $2v\equiv1$.
\end{proof}

For simply connected manifolds these sums appear in \cite[App.~A, B]{ACL}. The same proof gives
the odd case, where no parity condition appears:

\begin{lemma}[lattice Gauss sums, odd $N$]\label{lem:latticegaussodd}
Let $L$ be as above, $N$ odd, $a\in\Z$, $g=\gcd(a,N)$, $N_1=N/g$, $a_1=a/g$. Then
\[
\Godd_L(a):=\sum_{x\in L/NL}\ee(a\,x\cdot x/N)=g^bN_1^{b/2}\jac{a_1}{N_1}^b\eps_{N_1}^\sigma\neq0.
\]
\end{lemma}

\begin{example}[lattice Gauss sums by hand, $N=4$]\label{ex:gaussbyhand}
We evaluate $G_L(p)=\sum_{x\in L/4L}e^{\pi ip\,x\cdot x/4}$ directly and compare with
Lemma~\ref{lem:latticegauss}.

\emph{Step 1: $L=\langle1\rangle$ \textup{(}$b=\sigma=1$, odd\textup{)}.} The four terms
$x=0,1,2,3$ are $1$, $e^{\pi ip/4}$, $e^{\pi ip}=(-1)^p$ and $e^{9\pi ip/4}=e^{\pi ip/4}$, so
\[
G_{\langle1\rangle}(p)=1+(-1)^p+2e^{\pi ip/4}.
\]
\begin{center}
\begin{tabular}{llll}
\toprule
$p$ & direct sum & $(g,N_1,p_1)$, case & formula of Lemma~\ref{lem:latticegauss}\\
\midrule
$0$ & $1+1+2=4$ & $(4,1,0)$, (b) & $g^b=4$\\
$1$ & $2e^{\pi i/4}=\sqrt2(1+i)$ & $(1,4,1)$, (a) & $\sqrt4\,\varphi(1,4)=2e^{\pi i/4}$\\
$2$ & $1+1+2i=2+2i$ & $(2,2,1)$, (a) & $2\sqrt2\,\varphi(1,2)=2\sqrt2\,e^{\pi i/4}$\\
$3$ & $2e^{3\pi i/4}$ & $(1,4,3)$, (a) & $2\jac43e^{3\pi i/4}=2e^{3\pi i/4}$\\
$4$ & $1+1-2=0$ & $(4,1,1)$, (c) & $0$, because $L$ is odd\\
$6$ & $1+1-2i=2-2i$ & $(2,2,3)$, (a) & $2\sqrt2\jac23e^{3\pi i/4}=-2\sqrt2\,e^{3\pi i/4}$\\
\bottomrule
\end{tabular}
\end{center}
In the last row $\jac23=-1$ and $-e^{3\pi i/4}=e^{-\pi i/4}$, so the formula gives
$2\sqrt2\,e^{-\pi i/4}=2-2i$. The level $p=4$ is the only one with $v_2(p)=v_2(N)$, and it is
the only one at which the sum vanishes.

\emph{Step 2: $L=U$ \textup{(}$b=2$, $\sigma=0$, even\textup{)}.} Here
$x\cdot x=2x_1x_2$ and
\[
G_U(p)=\sum_{x_1\in\Z_4}\ \sum_{x_2\in\Z_4}\ee\Bigl(\frac{p\,x_1x_2}{4}\Bigr)
=\sum_{x_1\in\Z_4}4\cdot[\,px_1\equiv0\ (4)\,]=4\gcd(p,4),
\]
because the inner sum is the sum of a character of $\Z_4$, and $px_1\equiv0\pmod4$ has
$\gcd(p,4)$ solutions. So $G_U(p)=16,4,8,4,16$ for $p=0,1,2,3,4$, in agreement with
$|G_L(p)|=(Ng)^{b/2}=4g$; at $p=4$ the sum does not vanish because $U$ is even.

\emph{Step 3: the Enriques lattice $L=U\oplus E_8(-1)$ at $p=2$.} Now $g=2$, $N_1=2$,
$p_1=1$, $b=10$, $\sigma=-8$, and case (a) gives
\[
G_L(2)=g^bN_1^{b/2}\varphi(1,2)^{\sigma}=2^{10}\cdot2^5\cdot\bigl(e^{\pi i/4}\bigr)^{-8}=2^{15}.
\]
As a check by multiplicativity: $G_L(2)=G_U(2)\,G_{E_8(-1)}(2)=8\cdot G_{E_8(-1)}(2)$, and
the summand $i^{x\cdot x}$ of $G_{E_8(-1)}(2)$ depends only on $x$ modulo $2$, so
$G_{E_8(-1)}(2)=2^8\sum_{x\in E_8/2E_8}i^{-x\cdot x}=2^8\cdot2^4$, the last sum being the
Gauss sum of the refinement $H_0^4$ (Fact~\ref{fact:lattice2}). Indeed
$8\cdot2^{12}=2^{15}$. This is the value used in Example~\ref{ex:enriques}.
\end{example}

\subsection{Bundles, fluxes and instanton numbers}\label{sec:bundles}

A principal $PSU(N)$-bundle $P\to Y$ has an obstruction class $w(P)\in H^2(Y;\Z_N)$ to
lifting along $\Z_N\to SU(N)\to PSU(N)$, its \emph{'t~Hooft flux}; it is natural, and for
$N=2$, $PSU(2)=SO(3)$ and $w(P)=w_2(P)$. Over a closed oriented four-manifold the
\emph{instanton number} is $k(P)=-\frac1{2N}\langle p_1(\ad P),[X]\rangle$. For $P=E/\Z_N$
with $E$ an $SU(N)$-bundle, $k(P)=c_2(E)$; for a $U(N)$-bundle $\tilde E$ with
projectivisation $P$,
\begin{equation}\label{eq:kUN}
k(P)=c_2(\tilde E)-\tfrac{N-1}{2N}\,c_1(\tilde E)^2.
\end{equation}

\begin{fact}\label{fact:bundles}
\begin{enumerate}
\item \textup{(Dold--Whitney \cite{DW})} $SO(3)$-bundles $E$ over $X$ are classified by the
pair $(w_2(E),p_1(E))$, which satisfies $p_1(E)\equiv\Pq(w_2(E))\pmod4$; every such pair
occurs.
\item \textup{(Lifting)} $P$ lifts to $U(N)$ iff $\beta_Nw(P)=0$. Over a complex of
dimension at most four every class in $H^2(\,\cdot\,;\Z_N)$ is the flux of some
$PSU(N)$-bundle.
\item \textup{(Woodward \cite{Woodward})} Two $PSU(N)$-bundles over $X$ with the same flux and
the same instanton number are isomorphic, and for $N$ even
$k(P)\equiv-\frac{N-1}{2N}\Pq(w(P))\pmod1$ \textup{(}see also \cite{AST}\textup{)}.
\item \textup{(\cite{AHS,DK})} For an anti-self-dual connection $A$ the index of the operator
$d_A^*\oplus d_A^+$ from $\Omega^1(\ad P)$ to $\Omega^0(\ad P)\oplus\Omega^+(\ad P)$, i.e.\
$\dim H^1_A-\dim H^0_A-\dim H^2_A$ for the cohomology of the deformation complex, is
$4Nk-(N^2-1)(1-b_1+b_2^+)$ for $SU(N)$ and $-2p_1(E)-3(1-b_1+b_2^+)$ for $SO(3)$. We call it
the expected dimension.
\end{enumerate}
\end{fact}

The first statement of (b) follows from the map of central extensions from
$\Z_N\to SU(N)\to PU(N)$ to $U(1)\to U(N)\to PU(N)$, since the composite
$H^2(X;\Z_N)\to H^2(X;\underline{U(1)})\cong H^3(X;\Z)$ is $\beta_N$. The congruence in (c)
is used in this series in three situations: for $N=2$, where it is (a); for $U(N)$-liftable
bundles, where it follows from \eqref{eq:kUN} and (P1); and in general in
Corollary~\xr{III}{4.3}, Corollary~\xr{IV}{5.7} and Proposition~\xr{IV}{4.13},
where we rely on \cite{Woodward}.

\subsection{Covers}\label{sec:coverfacts}

Of the facts in this subsection only Fact~\ref{fact:enriques} is used in this paper.
Facts~\ref{fact:transfer}--\ref{fact:good} are needed in Papers~III and~IV and are recorded
here so that the background of the series is in one place.

\begin{fact}[transfer \cite{Hatcher,MS}]\label{fact:transfer}
Let $f\colon X'\to X$ be a map of degree $d\ne0$ between closed oriented $n$-manifolds and
$A$ a coefficient group. The transfer $f_!=\mathrm{PD}_X^{-1}f_*\mathrm{PD}_{X'}$ satisfies
$f_!f^*=d$ and, for $A=\Z$ or $A=\Z_N$ with the cup product induced by the multiplication of
$A$, $\langle x\cup f_!y,[X]\rangle=\langle f^*x\cup y,[X']\rangle$. A finite cover is
oriented by pull-back, so that its degree is positive. For a finite
cover of four-manifolds, $w_2(X')=f^*w_2(X)$, $\chi(X')=d\chi(X)$ and
$\sigma(X')=d\sigma(X)$.
\end{fact}

\begin{fact}[{Smith--Gysin sequence \cite{Bredon}; see also \cite[Cor.~12.3]{MS}}]\label{fact:smith}
For a double cover $f\colon X'\to X$ with class $u\in H^1(X;\Z_2)$ there is an exact
sequence $\cdots\to H^{k-1}(X;\Z_2)\xrightarrow{\cup u}H^k(X;\Z_2)\xrightarrow{f^*}
H^k(X';\Z_2)\xrightarrow{f_!}H^k(X;\Z_2)\xrightarrow{\cup u}\cdots$.
\end{fact}

\begin{fact}[Cartan--Leray \cite{BrownK}]\label{fact:CL}
Let $q\colon Y\to X$ be a regular cover with deck group $G$, $Y$ connected, $c_G\colon X\to
BG$ its classifying map, and $A$ an abelian group with trivial $G$-action. If $H^1(Y;A)=0$,
there is an exact sequence
\[
0\to H^2(G;A)\xrightarrow{c_G^*}H^2(X;A)\xrightarrow{q^*}H^2(Y;A)^G\to H^3(G;A)
\xrightarrow{c_G^*}H^3(X;A).
\]
Independently of the hypothesis on $H^1(Y;A)$, if $\{U_\alpha\}$ is a good cover of $X$ with
local sections $s_\alpha$ of $q$ and $s_\beta=\gamma_{\alpha\beta}s_\alpha$, then for a
normalised group $2$-cocycle $c$ the
\v Cech cocycle $(\alpha,\beta,\gamma)\mapsto c(\gamma_{\beta\gamma},\gamma_{\alpha\beta})$
represents $c_G^*[c]$.
\end{fact}

\begin{fact}[goodness; approximation \cite{SerreGC,Lueck94,LueckBook,EL}]\label{fact:good}
\begin{enumerate}
\item A group $\pi$ is \emph{good} if for every finite $\pi$-module $M$ and $k\ge1$ every
class in $H^k(\pi;M)$ restricts to zero on some subgroup of finite index. Finitely generated
free abelian groups, surface groups and polycyclic groups are good.
\item Let $Y$ be a finite connected CW complex with residually finite $\pi_1$ and
$\Gamma_0\supset\Gamma_1\supset\cdots$ normal subgroups of finite index $d_i$ with
$\bigcap\Gamma_i=1$. Then $b_k(Y_i)/d_i\to b_k^{(2)}(\widetilde Y)$. The $L^2$-Betti numbers
satisfy $\chi(Y)=\sum(-1)^kb_k^{(2)}$, Poincar\'e duality for closed manifolds, and
$b_0^{(2)}=0$ for infinite $\pi_1$.
\item If the indices are powers of $2$, then
$g_2=\lim_i\dim_{\F_2}H^1(\Gamma_i;\F_2)/d_i$ exists and $g_2\ge b_1^{(2)}$.
\end{enumerate}
\end{fact}

\begin{fact}[Enriques and K3 \cite{BHPV}]\label{fact:enriques}
The Enriques surface $X$ has $\pi_1=\Z_2$, universal cover K3, $b_1=0$, $b_2=10$,
$b_2^+=1$, $\sigma=-8$, $\chi=12$, and $H^2(X;\Z)\cong U\oplus E_8(-1)\oplus\Z_2$, where the
torsion class is the canonical class $K_X$ and $w_2(X)=\rho_2(K_X)\ne0$. The K3 surface is
simply connected and spin with $H^2\cong U^3\oplus E_8(-1)^2$, $\sigma=-16$, $\chi=24$.
\end{fact}

\section{The torsion form and lifting}\label{ch:torsion}

This section describes $(H^2(X;\Z_N),b_N,\Pq)$ in the presence of torsion.
Section~\ref{sec:lagr} recalls Taylor's filtration and proves it for every $N$.
Section~\ref{sec:marked} classifies, for $N=2$, the refinement together with the marking by
$R=\rho_2(T)$. Section~\ref{sec:unit} evaluates the Gauss sums at the invertible levels, and
Section~\ref{sec:lift} treats lifts of $PSU(N)$-bundles to $U(N)$.

\subsection{The torsion Lagrangian}\label{sec:lagr}

Choose a splitting $H^2(X;\Z)=\Lt\oplus T$ and put $A_N=\rho_N(\Lt)$, $R_N=\rho_N(T)$. The
submodule $R_N$ does not depend on the choice; $A_N$ does.

\begin{lemma}[duality over $\Z_N$]\label{lem:duality}
Let $M$ be a finite $\Z_N$-module with a perfect symmetric pairing $M\times M\to\Z_N$ and
$S\subseteq M$ a submodule. Then $|S^\perp|=|M|/|S|$ and $(S^\perp)^\perp=S$. In particular a
Lagrangian has $|S|^2=|M|$.
\end{lemma}

\begin{proof}
$\Z_N$ is an injective module over itself (Baer's criterion: a homomorphism $d\Z_N\to\Z_N$
sends $d$ to an element killed by $N/d$, i.e.\ a multiple of $d$). So the restriction
$\Hom(M,\Z_N)\to\Hom(S,\Z_N)$ is surjective, and $M\to\Hom(S,\Z_N)$, $x\mapsto b(x,\cdot)|_S$,
is surjective with kernel $S^\perp$. Since $|\Hom(S,\Z_N)|=|S|$ for a finite $\Z_N$-module,
$|S^\perp|=|M|/|S|$; applying this twice, $|(S^\perp)^\perp|=|S|$, and
$S\subseteq(S^\perp)^\perp$.
\end{proof}

\begin{theorem}[the torsion Lagrangian]\label{thm:lagr}
Let $N\ge2$.
\begin{enumerate}
\item $R_N\cong T/NT$, $A_N\cong L/NL$, $\im\rho_N=A_N\oplus R_N$, and
$R_N^\perp=\im\rho_N=\ker\beta_N$.
\item $b_N|_{R_N}=0$, and for $N$ even $\Pq|_{R_N}=0$ in $\Z_{2N}$.
\item For $t\in T$ and $x\in H_N$, $b_N(\rho_Nt,x)=N\lambda(t,\beta_Nx)$, where
$N\colon\frac1N\Z/\Z\xrightarrow{\cong}\Z_N$. The induced pairing
$R_N\times H_N/R_N^\perp\to\Z_N$ is perfect; via $\beta_N\colon H_N/R_N^\perp\cong T'[N]$ it is
the linking pairing $T/NT\times T'[N]\to\frac1N\Z/\Z$.
\item $H_N=A_N\perp M_N$ with $M_N=A_N^\perp\supseteq R_N$, $|M_N|=|R_N|^2$, and $R_N$ is a
Lagrangian of $M_N$. For $N$ even, on $A_N\cong L/NL$, $\Pq(\rho_N\hat x)=\hat x^2\bmod 2N$.
\item $w_2(X)\in R^\perp=\im\rho_2$. Moreover $w_2(X)\in R$ if and only if $L$ is even.
\end{enumerate}
\end{theorem}

For $N=2$, parts (a) and (b) are the filtration $0\subset R\subset R^\perp\subset H$ used by
Taylor \cite[Sec.~3]{Taylor}, who attributes it to Massey, with graded pieces of dimensions $r$, $b$, $r$; the outer pieces
are dual by the linking pairing and the middle piece is $L/2L$. Part (e) contains the
classical fact that $X$ is spin$^c$. We call $R_N$ the \emph{torsion Lagrangian}; it is a
Lagrangian of $M_N$, not of $H_N$ unless $b_2=0$.

\begin{proof}
(a) By Fact~\ref{fact:basic}(a), $\ker\rho_N=N\,H^2(X;\Z)$, so
$\im\rho_N\cong H^2(X;\Z)/N=\Lt/N\Lt\oplus T/NT$. The cup product of a torsion class with any
integral class is torsion in $H^4(X;\Z)\cong\Z$, hence zero; so $R_N\perp\im\rho_N$. By
Lemma~\ref{lem:duality} and Fact~\ref{fact:basic}(d),
$|R_N^\perp|=N^b|T/NT|^2/|T/NT|=|\im\rho_N|$, so $R_N^\perp=\im\rho_N$, which is
$\ker\beta_N$.

(b) $\rho_Nt\cup\rho_Nt'=\rho_N(t\cup t')=0$, and $\Pq(\rho_Nt)=t\cup t\bmod 2N=0$ by (P1).

(c) The formula is Lemma~\ref{lem:linking}. $\beta_N$ induces $H_N/R_N^\perp\cong T'[N]$ by
(a). The perfect pairing $\lambda$ identifies $T$ with $\Hom(T',\Q/\Z)$, hence $T/NT$ with
$\Hom(T',\Q/\Z)/N=\Hom(T'[N],\Q/\Z)$, because restriction to $T'[N]$ is surjective with
kernel the multiples of $N$ ($\Q/\Z$ is injective).

(d) The Gram matrix of $L$ has determinant $\pm1$, so $b_N$ is perfect on $A_N$ and
$H_N=A_N\perp M_N$ with $|M_N|=|H_N|/N^b=|T/NT|^2$. By (a), $R_N\perp A_N$, so
$R_N\subseteq M_N$, and the annihilator of $R_N$ in $M_N$ is
$(A_N\oplus R_N)\cap A_N^\perp=R_N$. The formula for $\Pq$ is (P1).

(e) For $t\in T$, Wu's formula and (b) give $b(\rho_2t,w)=b(\rho_2t,\rho_2t)=0$, so
$w\in R^\perp=\im\rho_2$. Write $w=\rho_2(\hat w_L+\tau)$ with $\hat w_L\in\Lt$, $\tau\in T$.
By Wu's formula $\hat w_L\cdot\hat x\equiv\hat x\cdot\hat x\pmod2$ for $\hat x\in\Lt$, so
$\hat w_L$ is a characteristic vector of $L$. Now $w\in R$ iff $\hat w_L\in2\Lt$, iff $0$ is
characteristic, iff $L$ is even.
\end{proof}

\noindent The statements of Theorem~\ref{thm:lagr} are summarised by the following diagram,
in which the row and the column are exact and the dashed line is the perfect pairing of
part~(c):
\[
\begin{tikzcd}[row sep=1.6em]
 & & 0\arrow[d] & & \\
0\arrow[r] & R_N\cong T/NT\arrow[r] & R_N^\perp=\im\rho_N\arrow[r]\arrow[d] & L/NL\arrow[r] & 0\\
 & & H_N\arrow[d,"\beta_N"] & & \\
 & & T'[N]\arrow[d]\arrow[uul,dashed,dash,bend left=25,"\text{linking}"] & & \\
 & & 0 & &
\end{tikzcd}
\]
So $H_N$ has three layers: the reduced torsion classes at the bottom, the lattice in the
middle, and the classes with non-zero Bockstein on top; the cup pairing pairs the bottom
with the top and the middle with itself.

The Lagrangian property alone does not determine the degenerate Gauss sums. What is needed
in addition is that $R_N$ is a direct summand, and this comes from topology.

\begin{lemma}[geometric splitting]\label{lem:split}
Let $Y$ have the homotopy type of a finite CW complex and $N\ge2$. Then
$R_N=\rho_N(\Tors H^2(Y;\Z))$ is a direct summand of $H^2(Y;\Z_N)$, hence of every submodule
$M$ with $R_N\subseteq M\subseteq H^2(Y;\Z_N)$.
\end{lemma}

\begin{proof}
The universal coefficient sequence
\[
0\to H^2(Y;\Z)\otimes\Z_N\xrightarrow{\ \iota\ }H^2(Y;\Z_N)\to\Tor(H^3(Y;\Z),\Z_N)\to0,
\]
with $\iota(c\otimes1)=\rho_N(c)$, splits: there is $s$ with $s\iota=\mathrm{id}$
\textup{(}\cite[Thm.~3A.3]{Hatcher}, applied to the cellular cochain complex of a finite CW
model of $Y$, which is a complex of free abelian groups\textup{)}. Since $H^2(Y;\Z)=\Lt\oplus T$, the module $T\otimes\Z_N$ is a summand of
$H^2(Y;\Z)\otimes\Z_N$, with projection $\mathrm{pr}$. Then $\iota\circ\mathrm{pr}\circ s$ is
a retraction of $H^2(Y;\Z_N)$ onto $\iota(T\otimes\Z_N)=R_N$, and it restricts to a retraction
of $M$.
\end{proof}

\begin{example}[a Lagrangian need not split]\label{ex:nonsplit}
Let $M=\Z_9$ with $b(x,y)=xy$ and $R=3\Z_9$. Then $b$ is perfect and $R^\perp=R$, but $R$ is
not a direct summand. For the quadratic function $x\mapsto x^2$ at level $3$,
$\sum_{x\in\Z_9}\ee(3x^2/9)=3\sum_{x\in\Z_3}\ee(x^2/3)=3\sqrt3\,i$, whereas a split Lagrangian
of order $3$ gives $|R|\cdot|R[3]|=9$ (Lemma~\ref{lem:metodd}).
\end{example}

\subsection{The marked classification for \texorpdfstring{$N=2$}{N=2}}\label{sec:marked}

By (P2), (P3) and Wu's formula, $\Pq\colon H\to\Z_4$ is a refinement of the cup form $b$ in the
sense of Section~\ref{sec:brown}, with characteristic element $w=w_2(X)$.

\begin{definition}\label{def:metabolic}
A \emph{metabolic triple} $(M,\Pq,R)$ is a refinement $\Pq$ of a non-degenerate form $(M,b)$
of dimension $2r$ with a Lagrangian $R$ on which $\Pq$ vanishes. The two models are
$M_r^0=H_0^r$, with $R$ spanned by the first basis vector of each plane, and
$M_r^1=H_0^{r-1}\perp C_1$ for $r\ge1$, where $C_1$ has basis $\tb,x_0$ with Gram matrix
$\bigl(\begin{smallmatrix}0&1\\1&1\end{smallmatrix}\bigr)$, $\Pq(\tb)=0$, $\Pq(x_0)=1$ (so
$\Pq(x_0+\tb)=3$), and $R$ is spanned by the first basis vectors of the $H_0$-planes and
$\tb$. As a refinement $C_1\cong\langle1\rangle\perp\langle3\rangle$; its characteristic
element is $\tb$.

A \emph{torsion form} is a quadruple $(H,b,\Pq,R)$ of a refinement and a subspace $R$ with
$b|_R=0$ and $\Pq|_R=0$. Its \emph{core} is $Q=R^\perp/R$ with the induced form and
refinement $\bar\Pq$ (well defined since $\Pq(x+\rho)=\Pq(x)$ for $x\in R^\perp$,
$\rho\in R$). The torsion form of $X$ is $\tau(X)=(H^2(X;\Z_2),\cup,\Pq,\rho_2(T))$.
\end{definition}

\begin{lemma}[metabolic normal form]\label{lem:metabolic}
In a metabolic triple the characteristic element $w$ lies in $R$, and
$(M,\Pq,R)\cong M_r^0$ if $w=0$, $\cong M_r^1$ if $w\ne0$, by isometries carrying $R$ to the
standard Lagrangian. In both cases $G(\Pq)=2^r$, i.e.\ $\Br(\Pq)=0$.
\end{lemma}

\begin{proof}
For $\rho\in R$, $b(\rho,w)=b(\rho,\rho)\equiv\Pq(\rho)=0$, so $w\in R^\perp=R$. Choose a
basis $\rho_1,\dots,\rho_r$ of $R$ with $\rho_1=w$ if $w\neq0$. The map $M\to R^*$,
$x\mapsto b(\cdot,x)|_R$, is surjective with kernel $R$, so there are $s_1,\dots,s_r$ with
$b(\rho_k,s_l)=\delta_{kl}$, and the $\rho_k,s_l$ form a basis. Replacing $s_l$ by
$s_l+\sum_{k<l}b(s_k,s_l)\rho_k$ makes the $s_l$ pairwise orthogonal and keeps
$b(\rho_k,s_l)=\delta_{kl}$. Replacing $s_l$ by $s_l+\rho_l$ changes $\Pq(s_l)$ by
$\Pq(\rho_l)+2b(s_l,\rho_l)=2$ and nothing else, so we may assume $\Pq(s_l)\in\{0,1\}$; and
$\Pq(s_l)\equiv b(s_l,s_l)=b(s_l,w)$, which is $1$ iff $w=\rho_1$ and $l=1$. The planes
$\langle\rho_l,s_l\rangle$ are pairwise orthogonal, and they are $\cong H_0$ if
$\Pq(s_l)=0$ and $\cong C_1$ if $\Pq(s_l)=1$. For the Gauss sum, sum over cosets $y'+R$:
$\Pq(y'+\rho)=\Pq(y')+2b(y',\rho)$, and $\sum_{\rho\in R}(-1)^{b(y',\rho)}$ is $|R|$ if
$y'\in R^\perp=R$ and $0$ otherwise. So $G=|R|=2^r$.
\end{proof}

\begin{theorem}[classification of torsion forms]\label{thm:marked}
Let $(H,b,\Pq,R)$ be a torsion form, $r=\dim R$, and put $\epsilon=0$ if the core $Q$ is odd
and $\epsilon=[w\neq0]$ if $Q$ is even. Then
\[
(H,b,\Pq,R)\cong(Q,\bar\Pq)\perp M_r^\epsilon,
\]
with $R$ going to the standard Lagrangian. Two torsion forms are isometric iff they have the
same $r$, isometric cores \textup{(}same dimension, parity and Brown invariant\textup{)} and
the same $\epsilon$.
\end{theorem}

\begin{proof}
Choose a complement $Q'$ of $R$ in $R^\perp$. The projection $Q'\to Q$ preserves $b$ and
$\Pq$, so $b|_{Q'}$ is non-degenerate and $H=Q'\perp M$ with $M=Q'^\perp$ of dimension $2r$.
Since $R\perp R^\perp\supseteq Q'$, $R\subseteq M$, and the annihilator of $R$ in $M$ is
$(Q'\oplus R)\cap Q'^\perp=R$; so $(M,\Pq|_M,R)$ is a metabolic triple. Write $w=w_{Q'}+w_M$;
these are the characteristic elements of $Q'$ and $M$, and $w_M\in R$ by
Lemma~\ref{lem:metabolic}. If $Q$ is odd, then $w_{Q'}\ne0$; choose a linear map
$\phi\colon Q'\to R$ with $\phi(w_{Q'})=w_M$ and replace $Q'$ by its graph
$\{q+\phi(q)\}$, which is again a complement of $R$ in $R^\perp$, isometric to $Q$, and now
contains $w$; for this choice $w_M=0$. If $Q$ is even, then $w_{Q'}=0$ for every choice and
$w_M=w$. Lemma~\ref{lem:metabolic} gives $(M,\Pq,R)\cong M_r^\epsilon$. The invariants $r$,
the core and the condition $w=0$ are defined without choices; conversely equal invariants
give an isometry by Fact~\ref{fact:brown} and Lemma~\ref{lem:metabolic}.
\end{proof}

\begin{theorem}[the torsion form of a four-manifold]\label{thm:tau}
The core of $\tau(X)$ is $(L/2L,\Pq_L)$: it has dimension $b_2$, the parity of $L$, and Brown
invariant $\sigma(X)\bmod8$. When $L$ is even, $\epsilon=[X\text{ is not spin}]$. Hence
$\tau(X)$ is determined by $(b_2,\,r,\,\sigma\bmod8,\,\text{parity of }L,\,[X\text{ spin}])$.
\end{theorem}

\begin{proof}
By Theorem~\ref{thm:lagr}(a),(d), $R^\perp/R\cong L/2L$ with induced refinement $\Pq_L$;
apply Fact~\ref{fact:lattice2} and Theorem~\ref{thm:marked}.
\end{proof}

\begin{corollary}[Morita's theorem \cite{Morita}; Taylor's proof \cite{Taylor}]\label{cor:morita}
$\Br(\Pq)=\sigma(X)\bmod8$, i.e.\ $\sum_{x\in H^2(X;\Z_2)}i^{\Pq(x)}=2^{h/2}e^{2\pi i\sigma(X)/8}$.
\end{corollary}

\begin{proof}
$\Br$ is additive, $\Br(\Pq_L)=\sigma$ and $\Br(M_r^\epsilon)=0$.
\end{proof}

\begin{corollary}[the refinement forgets the torsion]\label{cor:forget}
The refinement $(H,\Pq)$ alone is determined by $h$, by whether $X$ is spin, and by
$\sigma\bmod8$. For example, the Enriques surface $X$ and $Y=\#^6(\CP^2\#\CPb)$ have
isometric refinements, both $\cong\langle1\rangle^6\perp\langle3\rangle^6$, but different
torsion forms: $r=1$ for $X$ and $r=0$ for $Y$.
\end{corollary}

\begin{proof}
Fact~\ref{fact:brown} and Corollary~\ref{cor:morita}; the parity of $(H,b)$ is
$[w\ne0]$. Both examples have $h=12$, are not spin, and have $\sigma\equiv0\pmod8$.
\end{proof}

\begin{remark}[what is new here]\label{rem:newmarked}
The unmarked classification is Brown's, Theorem~\ref{thm:lagr} is Taylor's filtration, and
Corollary~\ref{cor:morita} is Morita's theorem. The additional content of this section is
the classification of the \emph{marked} form, with the new invariant $\epsilon$ (whether the
characteristic element can be moved into the core or must lie in $R$); it does not follow
from the unmarked classification, as Corollary~\ref{cor:forget} shows.
\end{remark}

\begin{proposition}[which torsion forms occur]\label{prop:real}
An abstract torsion form is isometric to $\tau(X)$ for some closed oriented smooth
four-manifold iff its core is odd, or even with Brown invariant $0$. In particular $E_0$ is
not the Pontryagin square of any closed oriented four-manifold.
\end{proposition}

\begin{proof}
Necessity is Theorem~\ref{thm:tau} with Fact~\ref{fact:lattice2}. For sufficiency we use
that torsion forms add under connected sum (Proposition~\ref{prop:sum}(a)) and the building
blocks $\CP^2$, $\CPb$ ($\tau=\langle1\rangle,\langle3\rangle$), $S^2\times S^2$
($\tau=H_0$, $R=0$), $S^1\times\RP^3$ ($b_2=0$, $T=\Z_2$, spin by
Proposition~\ref{prop:circle}, so $\tau=M_1^0$) and $S(3\gamma)=(S^2\times S^2)/\Z_2$
($b_2=0$, $T=\Z_2$, $w_2\ne0$ by Example~\ref{ex:S3gamma}, so $\tau=M_1^1$). An odd core
$\langle1\rangle^a\perp\langle3\rangle^c$ with $\dim R=r$ is realised by
$a\,\CP^2\#c\,\CPb\#r\,(S^1\times\RP^3)$; an even core $H_0^m$ by
$m\,(S^2\times S^2)\#r\,(S^1\times\RP^3)$ if $\epsilon=0$, and by
$m\,(S^2\times S^2)\#S(3\gamma)\#(r-1)(S^1\times\RP^3)$ if $\epsilon=1$.
\end{proof}

\begin{corollary}[the Enriques surface]\label{cor:enriquesform}
For the Enriques surface, $\tau(X)\cong H_0^5\perp C_1$ with $R=\langle\tb\rangle$ and
$\tb=\rho_2(K_X)=w_2(X)$. The square $\Pq$ takes the values $0,1,2,3$ on
$1056,1024,992,1024$ classes.
\end{corollary}

\begin{proof}
$L=U\oplus E_8(-1)$ is even, $r=1$, and $X$ is not spin (Fact~\ref{fact:enriques}); apply
Theorem~\ref{thm:tau}. In general, by Fourier inversion on $\Z_4$ and
Corollary~\ref{cor:morita}, the number of classes with $\Pq=j$ is
$2^{h-2}\bigl(1+(-1)^j[X\text{ spin}]\bigr)+2^{h/2-1}\cos\frac{\pi(\sigma-2j)}4$; here
$h=12$, $\sigma=-8$.
\end{proof}

\begin{example}[the four multiplicities by hand]\label{ex:countbyhand}
The numbers $1056,1024,992,1024$ can be obtained without Fourier inversion, from the normal
form $\tau(X)\cong H_0^5\perp C_1$. For a refinement $\Pq$ on a space $M$ let
$P_M(t)=\sum_{x\in M}t^{\Pq(x)}$, a polynomial modulo $t^4=1$; since $\Pq$ is additive on
orthogonal sums, $P_{M\perp M'}=P_MP_{M'}$.

\emph{Step 1.} On $H_0$ the four vectors $0,e,f,e+f$ have $\Pq=0,0,0,2$, so
$P_{H_0}=3+t^2$. On $C_1$ the vectors $0,\tb,x_0,x_0+\tb$ have $\Pq=0,0,1,3$, so
$P_{C_1}=2+t+t^3$.

\emph{Step 2.} With $s=t^2$, $s^2=1$, the binomial theorem gives $(3+s)^5=A+Bs$ with
\[
A=3^5+\tbinom52 3^3+\tbinom54 3=243+270+15=528,\qquad
B=\tbinom51 3^4+\tbinom53 3^2+1=405+90+1=496
\]
\textup{(}check: $A+B=4^5$ and $A-B=2^5$\textup{)}.

\emph{Step 3.} Using $t^4=1$ and $t^5=t$,
\begin{align*}
P_{\tau(X)}=(A+Bt^2)(2+t+t^3)&=2A+(A+B)\,t+2B\,t^2+(A+B)\,t^3\\
&=1056+1024\,t+992\,t^2+1024\,t^3 .
\end{align*}

\emph{Step 4: checks.} The total is $4096=2^{12}$. Morita's theorem:
$\sum_xi^{\Pq(x)}=1056-992+i(1024-1024)=64=2^{6}e^{2\pi i(-8)/8}$. Liftability: the classes
with $\Pq$ even are those with $b(x,\tb)=0$, i.e.\ the $U(2)$-liftable ones, and there are
$1056+992=2048$ of them, as in Corollary~\ref{cor:enriquesU2}; the $2048$ non-liftable
classes are split evenly between $\Pq=1$ and $\Pq=3$.
\end{example}

\subsection{Gauss sums at the invertible levels}\label{sec:unit}

For $N$ even and $p\in\Z$ let
$G_X(p)=\sum_{B\in H^2(X;\Z_N)}\ee\bigl(p\,\Pq(B)/2N\bigr)$.

\begin{theorem}[Gauss sums mod $N$]\label{thm:unit}
Let $N$ be even and $p\ge1$ prime to $N$. Then
\[
G_X(p)=N^{b_2/2}\,|T/NT|\,\varphi(p,N)^\sigma=N^{b_2/2}\,|T/NT|\,\jac Np^{\sigma}e^{\pi ip\sigma/4}.
\]
In particular $|G_X(p)|^2=|H^2(X;\Z_N)|$, and the phase does not depend on the torsion.
\end{theorem}

\begin{proof}
By Theorem~\ref{thm:lagr}(d) and (P2), $\Pq(a+m)=\Pq(a)+\Pq(m)$ for $a\in A_N$, $m\in M_N$,
so $G_X(p)$ is the product of the sums over $A_N$ and $M_N$. The first is
$G_L(p)=N^{b/2}\varphi(p,N)^\sigma$ (Lemma~\ref{lem:latticegauss}(a)). For the second, sum
over cosets $y'+R_N$ of $R_N$ in $M_N$: $\Pq(y'+\rho)=\Pq(y')+2b_N(y',\rho)$, and
$\sum_{\rho\in R_N}\ee(p\,b_N(y',\rho)/N)$ is $|R_N|$ if $p\,b_N(y',\cdot)$ vanishes on
$R_N$, i.e.\ (as $p$ is a unit) if $y'\in R_N^\perp\cap M_N=R_N$, and $0$ otherwise. So the
second factor is $|R_N|=|T/NT|$.
\end{proof}

For $N=2$, $p=1$ this is Morita's theorem again. The torsion contributes only a positive
real factor to every invertible Gauss sum; the degenerate levels
(Section~\ref{ch:sector}) behave differently.

\subsection{Lifting to \texorpdfstring{$U(N)$}{U(N)}}\label{sec:lift}

\begin{theorem}[$U(N)$-lifts]\label{thm:lift}
Let $N\ge2$ and let $P$ be a $PSU(N)$-bundle on $X$ with flux $x=w(P)\in H_N$. The following
are equivalent: \textup{(i)} $P$ lifts to $U(N)$; \textup{(ii)} $\beta_Nx=0$; \textup{(iii)}
$x\in R_N^\perp$, i.e.\ $\langle x\cup\rho_N(t),[X]\rangle=0$ for all $t\in T$; \textup{(iv)}
$\lambda(t,\beta_Nx)=0$ for all $t\in T$; \textup{(v)} $x=\rho_N(\hat c)$ for some
$\hat c\in H^2(X;\Z)$. If $\tilde P$ is a $U(N)$-lift, then $x=\pm\rho_N(c_1(\tilde P))$,
the sign depending only on conventions. Exactly $|H_N|(1-|T/NT|^{-1})$ of the flux sectors
are not $U(N)$-liftable.
\end{theorem}

\begin{proof}
(i)$\Leftrightarrow$(ii) is Fact~\ref{fact:bundles}(b); the rest is
Theorem~\ref{thm:lagr}(a),(c) and Lemma~\ref{lem:duality}. For the flux of a lift, the
obstruction class of $\tilde P$ for the central extension
$\Z_N\to SU(N)\times U(1)\to U(N)$, $(h,z)\mapsto zh$, maps to $w(P)$ under the projection to
$SU(N)$ and to the obstruction to an $N$-th root of $\det\tilde P$, which is
$\rho_Nc_1(\tilde P)$, under the projection to $U(1)$; the two identifications of the kernel
with $\Z_N$ differ by inversion.
\end{proof}

\begin{remark}\label{rem:translate}
For $N$ even and $\rho\in R_N$, $\Pq(x+\rho)=\Pq(x)+2b_N(x,\rho)$. So if $p$ is prime to
$N$, a flux $x$ is $U(N)$-liftable iff the weight $\Theta_p$ is invariant under translating
$x$ by $R_N$; this is the mechanism behind Theorem~\ref{thm:unit}. Fluxes in $R_N$ itself
are realised by the bundles $L_t\oplus\C^{N-1}$ with $c_1(L_t)=t\in T$; they have $\Pq=0$,
integral instanton number by \eqref{eq:kUN}, and every theta weight is $1$ on them.
\end{remark}

For $N=2$ the bundle is an $SO(3)$-bundle $E$ and $p_1(E)\equiv\Pq(w_2(E))\equiv
b(w_2(E),w_2(X))\pmod2$. So the parity of $p_1$ is the linear form $b(\cdot,w)$, while
liftability is the system of linear conditions $b(\cdot,R)=0$.

\begin{theorem}[$U(2)$-lifts and the parity of $p_1$]\label{thm:U2}
Let $E\to X$ be an $SO(3)$-bundle and $x=w_2(E)$.
\begin{enumerate}
\item $E$ lifts to $U(2)$ iff $x\in R^\perp$, and $p_1(E)\equiv b(x,w_2(X))\pmod2$.
\item ``$E$ lifts $\Rightarrow$ $p_1(E)$ even'' holds for all $E$ iff $w_2(X)\in R$, iff $L$
is even.
\item ``$p_1(E)$ even $\Rightarrow$ $E$ lifts'' holds for all $E$ iff
$R\subseteq\langle w_2(X)\rangle$, i.e.\ iff $r=0$, or $r=1$ with $L$ even and $X$ not spin.
\item $2^h-2^{h-r}$ classes $x$ have no lift. Among them, the number with $p_1$ even is
$2^{h-r}(2^{r-1}-1)$ if $L$ is even and $X$ is not spin; $2^h-2^{h-r}$ if $X$ is spin; and
$2^{h-r-1}(2^r-1)$ if $L$ is odd.
\end{enumerate}
In particular the two conditions ``$E$ lifts to $U(2)$'' and ``$p_1(E)$ is even'' coincide
for all $E$ iff $L$ is even and either $X$ is spin with $r=0$ or $X$ is not spin with
$r=1$.
\end{theorem}

\begin{proof}
(a) is Theorem~\ref{thm:lift} and Fact~\ref{fact:bundles}(a). Every $x$ is $w_2$ of some $E$.
(b) The implication holds for all $x$ iff $R^\perp\subseteq w^\perp$, iff $w\in R$, iff $L$ is
even (Theorem~\ref{thm:lagr}(e)). (c) It holds iff $w^\perp\subseteq R^\perp$, iff
$R\subseteq\langle w\rangle$; if $R=\langle w\rangle\ne0$ then $L$ is even and $X$ is not
spin, and conversely. (d) The set of classes with $p_1$ even and no lift is
$w^\perp\setminus(R+\langle w\rangle)^\perp$, of order
$|w^\perp|-2^{h-\dim(R+\langle w\rangle)}$; the three cases are $0\ne w\in R$, $w=0$, and
$w\notin R$.
\end{proof}

\begin{corollary}\label{cor:enriquesU2}
On the Enriques surface an $SO(3)$-bundle lifts to $U(2)$ iff $p_1(E)$ is even, iff
$\langle w_2(E)\cup w_2(X),[X]\rangle=0$. Exactly $2048$ of the $4096$ classes have no lift,
and all of them have $p_1$ odd. On the connected sum of two Enriques surfaces \textup{(}$r=2$,
$h=24$\textup{)} there are $2^{22}$ classes with $p_1$ even and no lift.
\end{corollary}

On $\CP^2$ every $SO(3)$-bundle lifts to $U(2)$, yet $p_1$ can be odd; on a spin manifold
every class has $p_1$ even, but the fraction $1-|T/2T|^{-1}=1-2^{-r}$ of the classes does not
lift. For general $N$ the fraction of the classes in $H^2(X;\Z_N)$ without a lift to $U(N)$
is $1-|T/NT|^{-1}$: it is zero for $S^1\times L(3,1)$ and $N=2$, one half for the Enriques
surface, and more than one half only if $T/2T$ has rank at least two. Theorem~\ref{thm:U2} says
exactly when the two conditions agree.

\section{The topological sector at every level}\label{ch:sector}

This section contains the main results. Throughout, $X$ is a closed connected oriented
four-manifold. For an integer $p$ and $N\ge2$ we write
\[
g=\gcd(p,N)\ (g=N\text{ if }p=0),\qquad N_1=N/g,\qquad p_1=p/g,
\]
so that $\gcd(p_1,N_1)=1$, and for $N$ even
\begin{equation}\label{eq:v2}
N_1\text{ and }p_1\text{ are both odd}\iff v_2(p)=v_2(N).
\end{equation}

\subsection{Definition and the known cases}

\begin{definition}\label{def:Z}
For $N$ even and $p\in\Z$ the \emph{topological sector} is
\[
Z_{N,p}(X)=\frac{|H^0(X;\Z_N)|}{|H^1(X;\Z_N)|}\sum_{B\in H^2(X;\Z_N)}\ee\Bigl(\frac{p\,\Pq(B)}{2N}\Bigr)
=\frac{N}{|H^1(X;\Z_N)|}\,G_X(p).
\]
It depends on $p$ only modulo $2N$. We write $h^1=\dim H^1(X;\F_2)=b_1+r$.
\end{definition}

The prefactor is the standard normalisation for gauging a one-form symmetry
\cite{KT,GKSW}; Theorem~\xr{IV}{4.4} shows that it is what a local lattice normalisation
produces, and Proposition~\ref{prop:circle} that it makes $Z_{N,p}(S^1\times M)$ the
dimension of a state space.

\begin{theorem}[known cases]\label{thm:known}
\begin{enumerate}
\item $Z_{2,0}=2^{\chi-1+h^1}$, $Z_{2,1}=\overline{Z_{2,3}}=2^{\chi/2}e^{2\pi i\sigma/8}$, and
$Z_{2,2}=[X\text{ spin}]\,2^{\chi-1+h^1}$.
\item For $N$ even and $p\ge1$ prime to $N$,
$Z_{N,p}(X)=N^{\chi/2}\varphi(p,N)^{\sigma}=N^{\chi/2}\jac Np^{\sigma}e^{\pi ip\sigma/4}$,
independently of the torsion.
\item $Z_{N,0}(X)=N^{\chi-1}|H^1(X;\Z_N)|$.
\end{enumerate}
\end{theorem}

\begin{proof}
(b) By Theorem~\ref{thm:unit} and Fact~\ref{fact:basic}(d),(e),
$Z_{N,p}=N^{1-b_1+b_2/2}\varphi^\sigma$ and $1-b_1+b_2/2=\chi/2$. (c)
$Z_{N,0}=N\,|H_N|/|H^1|=N^{1-b_1+b_2}|T/NT|$ and $1-b_1+b_2=\chi-1+b_1$. (a) The cases
$p=0,1,3$ are (b), (c) and complex conjugation; for $p=2$,
$\sum_B(-1)^{\Pq(B)}=\sum_B(-1)^{b(B,w)}$ is $2^h$ if $w=0$ and $0$ otherwise.
\end{proof}

These cases are due in substance to Kapustin and Thorngren \cite{KT}. The invertible levels
are exponentials of the Euler and signature counterterms; the levels $p=0$ and, for $N=2$,
$p=2$ see $H^1$ and hence the torsion. The rest of the section treats the remaining levels.

\subsection{What the filtration determines and what it does not}\label{sec:abstract}

Theorem~\ref{thm:lagr} describes $H_N$ in layers: the lattice $L/NL$, the torsion Lagrangian
$R_N\cong T/NT$, and the quotient $H_N/R_N^\perp\cong T'[N]$, which is paired with $R_N$ by
the linking form. Two questions have to be kept apart. First: if the cup pairing $b_N$ on
all of $H_N$ is known, do the axioms (P1)--(P3) determine the Gauss sums? They do
(Lemma~\ref{lem:translate}). Second: do the layers and the pairings between them determine
$b_N$? They do not, and the Gauss sum depends on the missing part
(Proposition~\ref{prop:abstract}).

\begin{lemma}[refinements of a fixed pairing]\label{lem:translate}
Let $N$ be even, $M$ a finite $\Z_N$-module with a perfect symmetric pairing
$b\colon M\times M\to\Z_N$, and $S\subseteq M$ a submodule. Let $Q,Q'\colon M\to\Z_{2N}$
satisfy $Q(x+y)=Q(x)+Q(y)+2b(x,y)$ and $Q(x)\equiv b(x,x)\pmod N$, and likewise for $Q'$.
Suppose that $Q=Q'$ on $S$ and that $Q$ vanishes on $S^\perp$. Then there is $r\in S^\perp$
with $Q'(x)=Q(x+r)$ for all $x\in M$. In particular
\[
\sum_{x\in M}\ee\Bigl(\frac{p\,Q'(x)}{2N}\Bigr)=\sum_{x\in M}\ee\Bigl(\frac{p\,Q(x)}{2N}\Bigr)
\qquad\text{for every }p\in\Z .
\]
This applies to a metabolic module with $S=R=R^\perp$, and to $M=H_N$ with
$S=R_N^\perp=\im\rho_N$, on which $\Pq$ is given by \textup{(P1)}, and $S^\perp=R_N$.
\end{lemma}

\begin{proof}
\emph{Step 1.} $D=Q'-Q$ is additive, because $Q$ and $Q'$ have the same polarisation $2b$,
and $D(x)\equiv b(x,x)-b(x,x)=0\pmod N$. So $D=N\chi$ for a homomorphism
$\chi\colon M\to\Z_2$, where $N\colon\Z_2\to\Z_{2N}$ is the inclusion; and $\chi|_S=0$.
\emph{Step 2.} $x\mapsto\frac N2\chi(x)\in\Z_N$ is a homomorphism $M\to\Z_N$, so by
perfectness there is $r\in M$ with $b(r,x)=\frac N2\chi(x)$ for all $x$. For $x\in S$ the
right-hand side vanishes, so $r\in S^\perp$. \emph{Step 3.} For all $x$,
\[
Q(x+r)=Q(x)+Q(r)+2\,b(x,r)=Q(x)+0+N\chi(x)=Q'(x),
\]
since $Q(r)=0$ and $2\colon\Z_N\to\Z_{2N}$ maps $\frac N2\chi(x)$ to $N\chi(x)$. \emph{Step 4.}
The sum of a function over $M$ is invariant under the translation $x\mapsto x+r$.
\end{proof}

So for a fixed pairing there is no freedom left in the Gauss sums: two refinements differ by
a translation by an element of the torsion Lagrangian. The freedom is in the pairing itself.

\begin{proposition}[the filtration does not determine the pairing]\label{prop:abstract}
Let $N=4$, $p=2$, and $M=\Z_2r\oplus\Z_2s$, regarded as a $\Z_4$-module, with
$R=\langle r\rangle$.
\begin{enumerate}
\item The perfect symmetric pairings $b\colon M\times M\to\Z_4$ for which $R$ is isotropic
are $b(r,r)=0$, $b(r,s)=2$, $b(s,s)=\beta$ with $\beta\in\{0,2\}$. For both, $R=R^\perp$ is a
direct summand, and the induced pairing $R\times M/R\to\Z_4$ is the same. The two pairings
are not isometric: $b(x,x)=0$ for all $x$ iff $\beta=0$.
\item For each $\beta$ the functions $Q\colon M\to\Z_8$ with
$Q(x+y)=Q(x)+Q(y)+2b(x,y)$, $Q(x)\equiv b(x,x)\pmod4$ and $Q|_R=0$ are $Q(0)=Q(r)=0$,
$Q(s)=c$, $Q(r+s)=c+4$ with $c\in\{0,2,4,6\}$, $c\equiv\beta\pmod4$, and
\[
\sum_{x\in M}\ee\bigl(2Q(x)/8\bigr)=2+2i^{c}=\begin{cases}4&\beta=0,\\0&\beta=2.\end{cases}
\]
\end{enumerate}
So the module, its split Lagrangian, the pairing between $R$ and $M/R$ and the axioms do not
determine the Gauss sum; the pairing $b$ does, in accordance with
Lemma~\ref{lem:translate}.
\end{proposition}

\begin{proof}
(a) Since $M$ has exponent $2$, every pairing takes values in $2\Z_4$. $R$ isotropic means
$b(r,r)=0$; then perfectness forces $b(r,s)=2$, and $b(s,s)=\beta\in\{0,2\}$ is free. The
Gram matrix divided by $2$ is invertible over $\F_2$, so $b$ is perfect, and
$R^\perp=\{x:b(x,r)=0\}=R$. Replacing $s$ by $s+r$ changes $b(s,s)$ by $2b(r,s)=4=0$, and
$b(r+s,r+s)=\beta$; so $\beta$ does not depend on the complement, and $b(x,x)$ takes the
values $0,0,\beta,\beta$. (b) $Q(s)=c$ must satisfy $c\equiv\beta\pmod4$, and then
$Q(r+s)=0+c+2b(r,s)=c+4$. The quadratic identity is consistent with $2r=2s=0$ because
$2Q(s)+2b(s,s)=2c+2\beta\equiv0\pmod8$. The sum is $1+1+i^c+i^{c+4}$. The two values of $c$
for a given $\beta$ differ by $4$, i.e.\ by the translation by $r$, as in
Lemma~\ref{lem:translate}.
\end{proof}

For the Enriques surface $T=\Z_2$, and $M_4\cong\Z_2^2$ has exactly this shape: $r$ is the
reduction of $K_X$, $s$ is a class with non-zero Bockstein, and the pairing between $R$ and
$M/R$ is the linking form. Which value of $\beta$ the cup pairing has is a question about
the cup square of a class that is not the reduction of an integral class; it cannot be
decided from the lattice, the torsion group and the linking form.
Proposition~\ref{prop:complement} below shows that $\beta=0$ for every closed oriented
four-manifold. This is the one place where the proof of the main theorem uses more than the
filtration, and the input is coefficient naturality of the Pontryagin square: it identifies
$b_4(s,s)\equiv\Pq_4(s)\pmod4$ with $\Pq_2(\red s)$, which vanishes because $\red s$ lies in
$R$. For odd $N$ the question does not arise, because a split Lagrangian then always has an
isotropic complement (Lemma~\ref{lem:metodd}).

\subsection{Reduction to the classes with \texorpdfstring{$p\,\beta_Nx=0$}{p beta x = 0}}

\begin{lemma}[reduction]\label{lem:reduction}
Let $N$ be even, $p\in\Z$, and $S_p=\{x\in H_N:p\,\beta_Nx=0\}=\beta_N^{-1}(T'[g])$. Then
$S_p\supseteq R_N^\perp$, $|S_p|=N^{b_2}\,|T/NT|\,|T/gT|$, and
\[
G_X(p)=\sum_{x\in S_p}\ee\Bigl(\frac{p\,\Pq(x)}{2N}\Bigr).
\]
\end{lemma}

\begin{proof}
For $y\in T'[N]$, $py=0$ iff $y\in T'[g]$; so $S_p=\beta_N^{-1}(T'[g])$, which contains
$\ker\beta_N=R_N^\perp$ and has order $|R_N^\perp|\,|T'[g]|$
(Theorem~\ref{thm:lagr}(a), Fact~\ref{fact:basic}(c)). Fix $x\in H_N$ and sum over the coset
$x+R_N^\perp$, writing its elements as $x+\rho_N\hat l+\rho_Nt$ with $\hat l\in\Lt/N\Lt$,
$t\in T/NT$. By (P1), (P2),
\[
\Pq(x+\rho_N\hat l+\rho_Nt)=\Pq(x)+\hat l^2+2b_N(x,\rho_N\hat l)+2b_N(x,\rho_Nt),
\]
so the coset sum contains the factor $\sum_{t\in T/NT}\ee\bigl(p\,b_N(x,\rho_Nt)/N\bigr)
=\sum_t\ee\bigl(\lambda(t,p\,\beta_Nx)\bigr)$ (Theorem~\ref{thm:lagr}(c)). By perfectness of
$\lambda$ this character of $T/NT$ is trivial iff $p\,\beta_Nx=0$. So the cosets outside
$S_p$ contribute $0$.
\end{proof}

Lemma~\ref{lem:reduction} is related to the general fact that a Gauss sum of a quadratic
function vanishes unless the function is trivial on the radical of its polarisation
\cite{Taylor,DM}, but it is not an instance of it: the cancellation above takes place along
the cosets of $R_N^\perp$, the character depends on the coset, and $R_N$ need not lie in the
radical of $p\,b_N$. The lemma does not evaluate $\Pq$ on $S_p\setminus R_N^\perp$; that needs
Lemma~\ref{lem:natural}.

\begin{lemma}[the reduction map]\label{lem:redmap}
Let $N$ be even, $\red\colon H_N\to H_{N_1}$ the reduction and $K=\ker(\red)$.
\begin{enumerate}
\item $\beta_{N_1}\circ\red=g\cdot\beta_N$.
\item $S_p=\red^{-1}(R_{N_1}^\perp)$; in particular $K\subseteq S_p$.
\item $\red(S_p)=R_{N_1}^\perp=\rho_{N_1}(H^2(X;\Z))$, and
$|K|=g^{b_2}\,|T/NT|\,|T/gT|\,/\,|T/N_1T|$.
\item $K=\iota_*H^2(X;\Z_g)$, where $\iota\colon\Z_g\to\Z_N$, $1\mapsto N_1$.
\end{enumerate}
\end{lemma}

\begin{proof}
(a) The coefficient sequence $0\to\Z\xrightarrow{N}\Z\to\Z_N\to0$ maps to
$0\to\Z\xrightarrow{N_1}\Z\to\Z_{N_1}\to0$ by multiplication by $g$, the identity and the
reduction; apply naturality of connecting homomorphisms. (b) $x\in S_p$ iff $g\beta_Nx=0$,
iff $\beta_{N_1}(\red x)=0$, iff $\red x\in R_{N_1}^\perp$ (Theorem~\ref{thm:lagr}(a) for
$N_1$). (c) $\rho_{N_1}=\red\circ\rho_N$ and $\rho_N(H^2(X;\Z))=R_N^\perp\subseteq S_p$ give
$R_{N_1}^\perp\subseteq\red(S_p)$; the reverse inclusion is (b). So $|K|=|S_p|/|R_{N_1}^\perp|$,
and $|R_{N_1}^\perp|=N_1^{b_2}|T/N_1T|$. (d) is the long exact sequence of
$0\to\Z_g\xrightarrow{\iota}\Z_N\to\Z_{N_1}\to0$.
\end{proof}

\noindent The proof of the main theorem takes place in the following diagram, whose two
middle rows are exact and whose squares commute by Lemma~\ref{lem:redmap}:
\[
\begin{tikzcd}[column sep=2.2em,row sep=1.8em]
 & H^2(X;\Z_g)\arrow[d,two heads,"\iota_*"'] & & H^2(X;\Z)/N_1\arrow[d,"\cong"',"\rho_{N_1}"] & \\
0\arrow[r] & K\arrow[r]\arrow[d,equal] & S_p\arrow[r,"\red"]\arrow[d,hook] & R_{N_1}^\perp\arrow[r]\arrow[d,hook] & 0\\
0\arrow[r] & K\arrow[r] & H_N\arrow[r,"\red"]\arrow[d,"\beta_N"'] & H_{N_1}\arrow[d,"\beta_{N_1}"] & \\
 & & T'[N]\arrow[r,"g"] & T'[N_1] &
\end{tikzcd}
\]
The weight $\Theta_p$ is summed over $S_p$ (Lemma~\ref{lem:reduction}). The strategy is to
push the sum along $\red$ to $R_{N_1}^\perp$, where the Pontryagin square is the square of
an integral class, and to control what happens along the fibres $K$, which are the image of
$H^2(X;\Z_g)$.

\subsection{The main theorem}

\begin{definition}\label{def:eps}
For $N$ even and $p\in\Z$ put $\eps_X(N,p)=1$ unless $v_2(p)=v_2(N)$. If $v_2(p)=v_2(N)$,
put $\eps_X(N,p)=1$ if $w_2(X)\in\rho_2(T[N/2])$ and $\eps_X(N,p)=0$ otherwise.
\end{definition}

\begin{theorem}[all levels, arbitrary torsion]\label{thm:main}
Let $X$ be a closed connected oriented four-manifold, $N$ even and $p\in\Z$. Then
\[
G_X(p)=\eps_X(N,p)\,|T/NT|\,|T/gT|\,G_L(p),\qquad
Z_{N,p}(X)=\eps_X(N,p)\,N^{1-b_1}\,|T/gT|\,G_L(p),
\]
with the lattice Gauss sum $G_L(p)$ of Lemma~\ref{lem:latticegauss}. In particular:
\begin{enumerate}
\item if $v_2(p)\ne v_2(N)$, then $Z_{N,p}(X)=N^{1-b_1}|T/gT|\,G_L(p)\ne0$;
\item if $v_2(p)=v_2(N)$, then $Z_{N,p}(X)\neq0$ iff $w_2(X)\in\rho_2(T[N/2])$, and in that
case $L$ is even and
$Z_{N,p}(X)=N^{1-b_1}g^{b_2}N_1^{b_2/2}\,|T/gT|\,\jac{2p_1}{N_1}^{b_2}\eps_{N_1}^{\sigma}$.
\end{enumerate}
\end{theorem}

\begin{proof}
By Lemma~\ref{lem:reduction}, $G_X(p)=\sum_{x\in S_p}\Theta(x)$ with
$\Theta(x)=\ee(p\,\Pq(x)/2N)=\ee(p_1\Pq(x)/2N_1)$; only $\Pq(x)$ modulo $2N_1$ matters. By
Lemma~\ref{lem:redmap}, $\red\colon S_p\to R_{N_1}^\perp$ is surjective with fibres of size
$|K|$, and $c\mapsto\rho_{N_1}(c)$ identifies $H^2(X;\Z)/N_1$ with $R_{N_1}^\perp$. For
$c=\hat l+t$ with $\hat l\in\Lt$, $t\in T$, we have $c^2=\hat l^2$.

\emph{Case A: $N_1$ even.} Then $p_1$ is odd. By Lemma~\ref{lem:natural}(a),
$\Pq(x)\equiv\Pq_{N_1}(\red x)\pmod{2N_1}$, so $\Theta(x)$ depends only on $\red x$, and for
$\red x=\rho_{N_1}(c)$, $\Pq_{N_1}(\rho_{N_1}c)=c^2\bmod 2N_1$ by (P1). Hence
\[
G_X(p)=|K|\sum_{c\in H^2(X;\Z)/N_1}\ee\Bigl(\frac{p_1c^2}{2N_1}\Bigr)
=|K|\,|T/N_1T|\sum_{\hat l\in\Lt/N_1\Lt}\ee\Bigl(\frac{p_1\hat l^2}{2N_1}\Bigr)
=|K|\,|T/N_1T|\,\frac{G_L(p)}{g^{b_2}},
\]
the last step as in the proof of Lemma~\ref{lem:latticegauss}. Inserting $|K|$ from
Lemma~\ref{lem:redmap}(c) gives $G_X(p)=|T/NT|\,|T/gT|\,G_L(p)$.

\emph{Case B: $N_1$ odd, $p_1$ even.} By \eqref{eq:split} with $p_1$ even,
$\Theta(x)=\ee(p_1v\,\Pq(x)/N_1)$ depends only on $\Pq(x)$ modulo $N_1$, which is
$\langle\red x\cup\red x,[X]\rangle=c^2=\hat l^2\bmod N_1$ by Lemma~\ref{lem:natural}(b). Since
$p_1v\equiv p_1/2\pmod{N_1}$, the summand is again $\ee(p_1\hat l^2/2N_1)$, and the
computation of Case~A applies verbatim.

\emph{Case C: $N_1$ and $p_1$ odd.} Now $g$ is even. By \eqref{eq:split},
$\Theta(x)=\chi(x)F(x)$ with $\chi(x)=(-1)^{\Pq(x)}$ and $F(x)=\ee(p_1v\,\Pq(x)/N_1)$. By
Lemma~\ref{lem:natural}(c), $\chi(x)=(-1)^{\langle w_2(X)\cup\red_2x,[X]\rangle}$ is a
character of $H_N$, and by Lemma~\ref{lem:natural}(b), $F$ depends only on $\red x$, so it is
constant on cosets of $K$ in $S_p$.

\emph{Step C1.} Summing over a coset $x+K\subseteq S_p$ gives
$F(x)\chi(x)\sum_{k\in K}\chi(k)$. If $\chi|_K$ is non-trivial, every coset sum vanishes and
$G_X(p)=0$.

\emph{Step C2.} If $\chi|_K$ is trivial, then $\chi|_{S_p}$ factors through
$S_p/K\cong R_{N_1}^\perp$, a group of odd order, so $\chi|_{S_p}$ is trivial.

\emph{Step C3.} If $\chi|_{S_p}$ is trivial, then $\Theta=F$ on $S_p$, and $L$ is even: for
$\hat l\in\Lt$, $\rho_N(\hat l)\in S_p$, so $1=\chi(\rho_N\hat l)=(-1)^{\hat l^2}$. As in
Case~B, $G_X(p)=|K|\,|T/N_1T|\sum_{\Lt/N_1\Lt}\ee(p_1v\hat l^2/N_1)$, and since $\hat l^2$
is even, $v\hat l^2=2v\cdot\hat l^2/2\equiv\hat l^2/2\pmod{N_1}$; so the summand is
$\ee(p_1\hat l^2/2N_1)$, the sum is $G_L(p)/g^{b_2}$ (Lemma~\ref{lem:latticegauss}(c) for even
$L$), and again $G_X(p)=|T/NT|\,|T/gT|\,G_L(p)$.

\emph{Step C4: when is $\chi|_K$ trivial?} By Lemma~\ref{lem:redmap}(d),
$K=\iota_*H^2(X;\Z_g)$, and the composite $\Z_g\xrightarrow{\iota}\Z_N\to\Z_2$ sends
$1\mapsto N_1\mapsto1$, so it is the reduction $\Z_g\to\Z_2$. Hence $\red_2(K)$ is the image
of the reduction $H^2(X;\Z_g)\to H$, and $\chi|_K$ is trivial iff $w_2(X)$ is orthogonal to
that image. By Lemma~\ref{lem:imred} with $M=g$ this holds iff $w_2(X)\in\rho_2(T[g/2])$;
and $\rho_2(T[g/2])=\rho_2(T[N/2])$, because $\rho_2$ kills the odd part of $T$ and
$v_2(g/2)=v_2(N/2)$ in Case~C.

\emph{Conclusion.} By \eqref{eq:v2}, Case~C is $v_2(p)=v_2(N)$. Dividing by
$|H^1(X;\Z_N)|/N=N^{b_1-1}|T/NT|$ gives $Z_{N,p}$. For (a) and (b), $G_L(p)=0$ only in case
(c) of Lemma~\ref{lem:latticegauss} with $L$ odd, and Step~C3 shows that $\eps=1$ forces $L$
even.
\end{proof}

\begin{lemma}[the image of reduction to $\Z_2$]\label{lem:imred}
Let $M$ be even and $\red_2\colon H^2(X;\Z_M)\to H=H^2(X;\Z_2)$ the reduction. Then
\begin{enumerate}
\item $\im(\red_2)=\beta_2^{-1}\bigl(\tfrac M2T'[M]\bigr)\supseteq R^\perp$;
\item for $w\in H$: $w\perp\im(\red_2)$ iff $w\in\rho_2(T[M/2])$.
\end{enumerate}
\end{lemma}

\begin{proof}
(a) By Lemma~\ref{lem:redmap}(a) (with $N=M$, $N_1=2$), $\beta_2\circ\red_2=\frac M2\beta_M$,
and $\beta_M$ maps onto $T'[M]$; so $\beta_2(\im\red_2)=\frac M2T'[M]$. Conversely let
$\beta_2z=\frac M2s$ with $s=\beta_My$. Then $\beta_2(z-\red_2y)=0$, so
$z-\red_2y=\rho_2(c)=\red_2(\rho_Mc)$ and $z\in\im\red_2$. Finally
$R^\perp=\ker\beta_2$.

(b) If $w\perp\im\red_2$, then $w\perp R^\perp$, so $w\in R$; write $w=\rho_2(t)$ with
$t\in T$ well defined modulo $2T$. For $z\in\im\red_2$, $b(\rho_2t,z)=2\lambda(t,\beta_2z)$
(Theorem~\ref{thm:lagr}(c)), and $\beta_2z$ runs over $\frac M2T'[M]$. So
$w\perp\im\red_2$ iff $\lambda(\frac M2t,s)=0$ for all $s\in T'[M]$. The annihilator of
$T'[M]$ in $T$ under $\lambda$ is $MT$ (a homomorphism $T'\to\Q/\Z$ vanishing on $T'[M]$
factors through multiplication by $M$). So the condition is $\frac M2t\in MT$, i.e.\
$\frac M2(t-2u)=0$ for some $u\in T$, i.e.\ some representative of $t$ modulo $2T$ lies in
$T[M/2]$.
\end{proof}

\subsection{Spin-\texorpdfstring{$\Z_N$}{ZN} structures, the twist, and the height}\label{sec:spinZN}

\begin{definition}\label{def:spinZN}
For $N$ even let $\Spin^{\Z_N}(4)=(\Spin(4)\times\Z_N)/\langle(-1,N/2)\rangle$. It maps onto
$SO(4)\times\Z_{N/2}$ with kernel $\Z_2$. A \emph{Spin-$\Z_N$ structure} on $X$ is a lift of
the frame bundle times some principal $\Z_{N/2}$-bundle along this map. For $N=2$ this is a
spin structure; for $N=4$ these are the Spin-$\Z_4$ structures of \cite{TY,GEM}. A
Spin-$\Z_N$ structure is a reduction of a spin$^c$ structure whose $c_1$ is torsion of order
dividing $N/2$.
\end{definition}

\begin{theorem}[existence of Spin-$\Z_N$ structures]\label{thm:spinZN}
$X$ admits a Spin-$\Z_N$ structure iff $w_2(X)\in\rho_2(T[N/2])$. Consequently, for
$v_2(p)=v_2(N)$,
\[
Z_{N,p}(X)\ne0\iff X\text{ admits a Spin-}\Z_N\text{ structure.}
\]
\end{theorem}

\begin{proof}
Let $a\in H^1(X;\Z_{N/2})$ be a $\Z_{N/2}$-bundle. Lifting the transition functions of the
frame bundle to $\Spin(4)$ and those of $a$ to $\Z_N$, the cocycle defects represent
$w_2(X)$ and the Bockstein $\delta'(a)$ of
$0\to\Z_2\xrightarrow{N/2}\Z_N\to\Z_{N/2}\to0$, and the defect of the pair in the kernel
$\Z_2$ is their sum (since $[-1,0]=[1,N/2]$). So a lift exists iff $w_2(X)=\delta'(a)$ for
some $a$. The sequence $0\to\Z\xrightarrow{N/2}\Z\to\Z_{N/2}\to0$ maps to the one above by
reduction mod $2$, reduction mod $N$ and the identity, so $\delta'=\rho_2\circ\beta_{N/2}$,
and the image of $\beta_{N/2}\colon H^1(X;\Z_{N/2})\to H^2(X;\Z)$ is the $N/2$-torsion
$T[N/2]$. The last statement is Theorem~\ref{thm:main}(b).
\end{proof}

\noindent The coefficient sequences used in the proof, and the resulting factorisation of
$\delta'$, are
\[
\begin{tikzcd}[column sep=2em]
0\arrow[r] & \Z\arrow[r,"N/2"]\arrow[d,"\bmod 2"'] & \Z\arrow[r]\arrow[d,"\bmod N"] & \Z_{N/2}\arrow[r]\arrow[d,equal] & 0\\
0\arrow[r] & \Z_2\arrow[r,"N/2"] & \Z_N\arrow[r] & \Z_{N/2}\arrow[r] & 0
\end{tikzcd}
\qquad
\begin{tikzcd}[column sep=2em]
H^1(X;\Z_{N/2})\arrow[r,"\beta_{N/2}"]\arrow[dr,"\delta'"'] & T[N/2]\subseteq H^2(X;\Z)\arrow[d,"\rho_2"]\\
 & H^2(X;\Z_2)
\end{tikzcd}
\]
For the Enriques surface and $N=4$: $H^1(X;\Z_2)=\langle u\rangle$,
$\beta_2u=K_X$ and $\delta'(u)=\rho_2(K_X)=w_2(X)$, so the double cover
$\mathrm{K3}\to X$ itself is the $\Z_2$-bundle of a Spin-$\Z_4$ structure.

The next proposition makes the comparison with \cite[App.~E]{HLS} precise: the factor
$\eps_X(N,p)$ is the partition function of the coupling $\pi\int w_2\cup b$ of a $\Z_g$
two-form field, normalised by the number of fields, and the existence of a Spin-$\Z_N$
structure is the existence of a $\Z_N$-valued $1$-cochain $a$ with
$\delta a=\frac N2w_2$.

\begin{proposition}[the defect as a $w_2$-twist]\label{prop:twist}
Let $N$ be even, $v_2(p)=v_2(N)$ and $g=\gcd(p,N)$ \textup{(}so $g$ is even\textup{)}. Then
\[
\eps_X(N,p)=\frac1{|H^2(X;\Z_g)|}\sum_{b\in H^2(X;\Z_g)}(-1)^{\langle w_2(X)\cup\red_2b,[X]\rangle},
\]
and the following are equivalent: \textup{(i)} $\eps_X(N,p)=1$; \textup{(ii)}
$w_2(X)\in\rho_2(T[N/2])$; \textup{(iii)} $j_*w_2(X)=0$ in $H^2(X;\Z_N)$, where
$j\colon\Z_2\to\Z_N$, $1\mapsto N/2$; \textup{(iv)} $X$ admits a Spin-$\Z_N$ structure.
\end{proposition}

\begin{proof}
The sum of the character $b\mapsto(-1)^{\langle w_2\cup\red_2b,[X]\rangle}$ of
$H^2(X;\Z_g)$ is $|H^2(X;\Z_g)|$ if $w_2\perp\red_2H^2(X;\Z_g)$ and $0$ otherwise; by
Lemma~\ref{lem:imred}(b) and Step~C4 the first case is $w_2\in\rho_2(T[g/2])=\rho_2(T[N/2])$.
This proves the formula and (i)$\Leftrightarrow$(ii). (ii)$\Leftrightarrow$(iii): in the long
exact sequence of $0\to\Z_2\xrightarrow{j}\Z_N\to\Z_{N/2}\to0$,
$\ker j_*=\im\delta'=\rho_2(T[N/2])$ by the proof of Theorem~\ref{thm:spinZN}.
(ii)$\Leftrightarrow$(iv) is Theorem~\ref{thm:spinZN}.
\end{proof}

\begin{definition}\label{def:ht}
The \emph{$2$-adic height} of $X$ is $\hgt(X)=\min\{k\ge0:w_2(X)\in\rho_2(T[2^k])\}$, with
$\hgt(X)=\infty$ if $w_2(X)\notin R$.
\end{definition}

\begin{corollary}\label{cor:ht}
\begin{enumerate}
\item $\hgt(X)=0$ iff $X$ is spin; $\hgt(X)<\infty$ iff $L$ is even, iff $X$ admits a
spin$^c$ structure with torsion $c_1$; and $2^{\hgt(X)}$ is then the least order of such a
$c_1$.
\item $X$ admits a Spin-$\Z_N$ structure iff $\hgt(X)\le v_2(N)-1$. So existence depends
only on $v_2(N)$.
\item For $a\ge1$: $Z_{2^a,2^a}(X)\neq0$ iff $\hgt(X)\le a-1$. Hence the sequence
$(Z_{2^a,2^a}(X))_{a\ge1}$ determines $\hgt(X)$.
\item If the $2$-primary part of $T$ has exponent at most $2$, then
$\hgt(X)\in\{0,1,\infty\}$.
\end{enumerate}
\end{corollary}

\begin{proof}
(a) $\rho_2(T[1])=0$; $w_2\in R$ iff $L$ is even (Theorem~\ref{thm:lagr}(e)). A spin$^c$
structure has $c_1$ an integral lift of $w_2$, and every integral lift occurs, because
tensoring a spin$^c$ structure with a line bundle of class $a$ adds $2a$ to $c_1$ and the
lifts of $w_2$ form a coset of $2H^2(X;\Z)$. If $t\in T$ is a lift, so is its $2$-primary
component, because the component of odd order lies in $2T$; so the least order of a torsion
lift is a power of $2$, namely $2^{\hgt(X)}$. (b) $\rho_2(T[N/2])=\rho_2(T[2^{v_2(N)-1}])$
because $\rho_2$ kills the odd part of $T$; apply Theorem~\ref{thm:spinZN}. (c) is (b) with
$p=N=2^a$. (d) Then $\rho_2(T[2])=R$.
\end{proof}

\begin{proposition}[the Pontryagin square on the complement]\label{prop:complement}
Let $N_1$ be even and $s\in M_N\cap S_p$. Then $\Pq_N(s)\equiv0\pmod{2N_1}$. In particular,
for $T=\Z_2$, $N=4$, $p=2$, every $s\in M_4$ has $\Pq_4(s)\in\{0,4\}$ and $b_4(s,s)=0$: in
Proposition~\ref{prop:abstract} only $\beta=0$ is realised by four-manifolds.
\end{proposition}

\begin{proof}
By Lemma~\ref{lem:redmap}(b), $\red s\in R_{N_1}^\perp=A_{N_1}\oplus R_{N_1}$. Cup products
commute with reduction and $\red(A_N)=A_{N_1}$, so $\red s\in A_{N_1}^\perp$, hence
$\red s\in R_{N_1}$. By Lemma~\ref{lem:natural}(a) and Theorem~\ref{thm:lagr}(b),
$\Pq_N(s)\equiv\Pq_{N_1}(\red s)=0\pmod{2N_1}$. For $T=\Z_2$ and $N=4$, $T'[4]=T'[2]$, so
$S_2=H_4$, and (P3) gives $b_4(s,s)\equiv\Pq_4(s)\equiv0\pmod4$.
\end{proof}

\subsection{Odd \texorpdfstring{$N$}{N}}\label{sec:odd}

For odd $N$ the cup square $q_N(x)=\langle x\cup x,[X]\rangle\in\Z_N$ carries all the
information, because $2$ is invertible. It satisfies $q_N(x+y)=q_N(x)+q_N(y)+2b_N(x,y)$ and
$q_N(\rho_N\hat x)=\hat x\cdot\hat x\bmod N$; in particular $q_N|_{R_N}=0$.

\begin{definition}\label{def:Zodd}
For $N\ge3$ odd and $a\in\Z$ let
$\Zodd_{N,a}(X)=\dfrac{N}{|H^1(X;\Z_N)|}\displaystyle\sum_{x\in H_N}\ee\Bigl(\frac{a\,q_N(x)}{N}\Bigr)$.
\end{definition}

\begin{remark}[the physical label]\label{rem:oddlabel}
For a $PSU(N)$-bundle with flux $w$ and $N$ odd, the fractional part of the instanton number
is $k\equiv-\frac{N-1}2\cdot\frac{q_N(w)}N\pmod1$ \cite{Woodward,AST}; for $U(N)$-liftable
bundles this follows from \eqref{eq:kUN}. Shifting $\theta$ by $2\pi p$ therefore multiplies
the sector $w$ by $\ee(\bar2p\,q_N(w)/N)$ with $\bar2=(N+1)/2$ the inverse of $2$ modulo
$N$, so the topological sector of $(SU(N)/\Z_N)_p$ is $\Zodd_{N,\bar2p}$, and
$\gcd(\bar2p,N)=\gcd(p,N)$.
\end{remark}

\begin{lemma}[metabolic factor, odd $N$]\label{lem:metodd}
Let $N$ be odd and $T$ arbitrary. Then there is a submodule $S\subseteq M_N$ with
$M_N=R_N\oplus S$, $b_N|_S=0$, and $S\cong\Hom(R_N,\Z_N)$ via $s\mapsto b_N(\cdot,s)|_{R_N}$.
For every $a\in\Z$ with $g=\gcd(a,N)$,
\[
\sum_{y\in M_N}\ee\bigl(a\,q_N(y)/N\bigr)=|T/NT|\cdot|T/gT|.
\]
More generally, for $N$ odd and every finite $\Z_N$-module $M$ with a perfect symmetric
pairing $b$ and a Lagrangian $R$ that is a direct summand,
$\sum_{y\in M}\ee(a\,b(y,y)/N)=|R|\cdot|R[a]|$; without the summand hypothesis this is false
\textup{(}Example~\ref{ex:nonsplit}\textup{)}.
\end{lemma}

\begin{proof}
By Lemma~\ref{lem:split}, $M_N=R_N\oplus S_0$. The map $S_0\to\Hom(R_N,\Z_N)$,
$s\mapsto b_N(s,\cdot)|_{R_N}$, has kernel $S_0\cap R_N=0$ and
$|S_0|=|M_N|/|R_N|=|R_N|$, so it is an isomorphism; likewise $R_N\to\Hom(S_0,\Z_N)$. Hence
there is a unique homomorphism $\phi\colon S_0\to R_N$ with
$b_N(\phi(s),s')=-\bar2\,b_N(s,s')$ for all $s'\in S_0$. Put $S=\{s+\phi(s)\}$. Then
$M_N=R_N\oplus S$, and since $b_N|_{R_N}=0$,
\[
b_N(s+\phi(s),s'+\phi(s'))=(1-2\cdot\bar2)\,b_N(s,s')=-N\,b_N(s,s')=0.
\]
So $q_N|_S=0$, $q_N(\rho+s)=2b_N(\rho,s)$, and
$\sum_y\ee(aq_N(y)/N)=\sum_{s\in S}\sum_{\rho\in R_N}\ee(b_N(\rho,2as)/N)=|R_N|\cdot|S[a]|$,
because the inner character sum vanishes unless $2as=0$, i.e.\ $as=0$. Finally
$S\cong\Hom(R_N,\Z_N)\cong T/NT$, whose $a$-torsion has order $|T/gT|$.
\end{proof}

For $N$ even and $|T|$ odd one can halve elements of $M_N$ instead of the coefficient and
obtain an isotropic complement on which $\Pq$ vanishes; this gives Theorem~\ref{thm:main}
for odd torsion by algebra alone. For $N$ even and $2$-primary torsion neither halving is
available, which is why Lemma~\ref{lem:natural} is needed.

\begin{theorem}[all levels, odd $N$, arbitrary torsion]\label{thm:odd}
Let $N\ge3$ be odd, $a\in\Z$, $g=\gcd(a,N)$, $N_1=N/g$, $a_1=a/g$. Then
\[
\Zodd_{N,a}(X)=N^{1-b_1}\,|T/gT|\,\Godd_L(a)
=N^{1-b_1}\,|T/gT|\,g^{b_2}N_1^{b_2/2}\jac{a_1}{N_1}^{b_2}\eps_{N_1}^\sigma\neq0.
\]
\end{theorem}

\begin{proof}
Theorem~\ref{thm:lagr}(d) holds for every $N$, so $H_N=A_N\perp M_N$ and the sum is the
product of the sum over $A_N\cong L/NL$, which is $\Godd_L(a)$
(Lemma~\ref{lem:latticegaussodd}), and the sum over $M_N$, which is $|T/NT|\,|T/gT|$
(Lemma~\ref{lem:metodd}). Divide by $|H^1(X;\Z_N)|/N=N^{b_1-1}|T/NT|$.
\end{proof}

\begin{corollary}\label{cor:odd}
Let $N$ be odd.
\begin{enumerate}
\item If $\gcd(a,N)=1$, then $\Zodd_{N,a}(X)=N^{\chi/2}\bigl(\jac aN\eps_N\bigr)^\sigma$,
independently of the torsion; and $\Zodd_{N,0}(X)=N^{\chi-1}|H^1(X;\Z_N)|$.
\item The function $(N,a)\mapsto\Zodd_{N,a}(X)$ determines and is determined by
$(b_1,b_2,\sigma\bmod4,T_{\mathrm{odd}})$, where $T_{\mathrm{odd}}$ is the odd part of $T$.
So the odd sector sees neither the $2$-primary torsion, nor the spin type, nor
$\sigma\bmod8$.
\end{enumerate}
\end{corollary}

\begin{proof}
(a) $\jac aN^{b_2}=\jac aN^{\sigma}$ since $b_2-\sigma$ is even. (b) In
Theorem~\ref{thm:odd}, $|T/gT|$ depends only on $T_{\mathrm{odd}}$ and $\eps_{N_1}^\sigma$
only on $\sigma\bmod4$. Conversely $\Zodd_{3,1}=3^{\chi/2}i^\sigma$ gives $\chi$ and
$\sigma\bmod4$; for an odd prime $q$, $\log_q\Zodd_{q^k,0}=k(\chi-1+b_1)+\log_q|T/q^kT|$
gives $b_1$ from the eventual slope, then $b_2$, and all $|T/q^kT|$, which determine the
$q$-primary part of $T$.
\end{proof}

\subsection{What the topological sector detects}\label{sec:detects}

\begin{corollary}[a twisted $\Z_g$ gauge theory times an invertible theory]\label{cor:product}
Let $N$ be even, $p\in\Z$, and let $Z_{g,0}(X)=g^{\chi-1}|H^1(X;\Z_g)|$ be the untwisted
$\Z_g$ two-form gauge theory \textup{(}$Z_{1,0}=1$\textup{)}. Put
$Z^{\mathrm{inv}}_{N_1,p_1}=Z_{N_1,p_1}$ if $N_1$ is even,
$Z^{\mathrm{inv}}_{N_1,p_1}=\Zodd_{N_1,2p_1}$ if $N_1\ge3$ is odd, and
$Z^{\mathrm{inv}}_{1,p_1}=1$; these are invertible theories, of modulus $N_1^{\chi/2}$. Then
\[
Z_{N,p}(X)=\eps_X(N,p)\cdot Z_{g,0}(X)\cdot Z^{\mathrm{inv}}_{N_1,p_1}(X).
\]
For $v_2(p)=v_2(N)$ the product of the first two factors is
\[
\frac{g}{|H^1(X;\Z_g)|}\sum_{b\in H^2(X;\Z_g)}(-1)^{\langle w_2(X)\cup\red_2b,[X]\rangle},
\]
the $\Z_g$ two-form gauge theory with the coupling $\pi\int w_2\cup b$.
\end{corollary}

\begin{proof}
$Z_{g,0}=g^{1-b_1+b_2}|T/gT|$ by Theorem~\ref{thm:known}(c) (and
Corollary~\ref{cor:odd}(a) for odd $g$). The invertible factor is
$N_1^{1-b_1+b_2/2}$ times $\varphi(p_1,N_1)^\sigma$, respectively
$\bigl(\jac{2p_1}{N_1}\eps_{N_1}\bigr)^\sigma$. The product is
$N^{1-b_1}g^{b_2}N_1^{b_2/2}|T/gT|$ times the same phase, which is
$N^{1-b_1}|T/gT|\,G_L(p)$ by Lemma~\ref{lem:latticegauss} whenever $G_L(p)\neq0$; in the
remaining case, (c) with $L$ odd, $\eps_X(N,p)=0$ by Corollary~\ref{cor:ht}(a). The last
statement is Proposition~\ref{prop:twist}.
\end{proof}

This is the statement of \cite[App.~E]{HLS}, as an identity of partition functions on every
closed oriented four-manifold. For odd $N$ the same decomposition holds without any twist,
by Theorem~\ref{thm:odd}.

\begin{theorem}[complete invariants of the topological sector]\label{thm:complete}
The function $(N,p)\mapsto Z_{N,p}(X)$, $N$ even, $p\in\Z_{2N}$, determines and is determined
by
\[
\bigl(b_1,\ b_2,\ \sigma\bmod8,\ \text{the isomorphism class of }T,\ \hgt(X)\bigr).
\]
The odd levels of Section~\ref{sec:odd} add nothing to this.
\end{theorem}

\begin{proof}
\emph{Determined by.} In Theorem~\ref{thm:main}, $|T/gT|$ depends on $T$, $\eps_X(N,p)$ on
$\hgt(X)$ (Corollary~\ref{cor:ht}(b)), and $G_L(p)$ on $b_2$, the parity of $L$ (which is
even iff $\hgt<\infty$) and $\sigma$ through an eighth root of unity to the power $\sigma$.

\emph{Determines.} (i) $Z_{N,0}=N^{1-b_1+b_2}|T/NT|$. For $N=2^k$, $|T/2^kT|$ is eventually
constant, so $\log_2Z_{2^k,0}$ determines $1-b_1+b_2$ and all $|T/2^kT|$; for an odd prime
$q$, $Z_{2q^k,0}$ then determines $|T/q^kT|$. These numbers determine $T$: the number of
cyclic summands of order divisible by $q^k$ is $\log_q(|T/q^kT|/|T/q^{k-1}T|)$. (ii)
$Z_{2,1}=2^{\chi/2}e^{2\pi i\sigma/8}$ determines $\chi$ and $\sigma\bmod8$, hence $b_1$ and
$b_2$. (iii) $\hgt(X)$ is determined by Corollary~\ref{cor:ht}(c). The statement on odd
levels is Corollary~\ref{cor:odd}(b).
\end{proof}

So the only information that the degenerate levels add to
$(b_1,b_2,\sigma\bmod8,T)$, which are visible at $p=0$ and $p=1$, is the height. The first
case in which it can exceed $1$ is a summand $\Z_4$ in $T$ with $w_2$ the reduction of a
generator.

\subsection{Four-manifolds of every height}\label{sec:heights}

\begin{proposition}\label{prop:htcrit}
Suppose that the $2$-primary part of $T$ is cyclic of order $2^k$ with $k\ge1$, that $L$ is
even, and that $X$ is not spin. Then $\hgt(X)=k$.
\end{proposition}

\begin{proof}
Write $T=\Z_{2^k}\langle t\rangle\oplus T_{\mathrm{odd}}$. Since $L$ is even and $X$ is not
spin, $0\ne w_2\in R=\rho_2(T)\cong T/2T\cong\Z_2$, so $w_2=\rho_2(t)$. For $j<k$,
$T[2^j]\subseteq 2T+T_{\mathrm{odd}}$, so $\rho_2(T[2^j])=0$; and $t\in T[2^k]$.
\end{proof}

\begin{fact}[spin structures and $2$-handles \cite{Kirby,GS}]\label{fact:handle}
Let $W_0$ be a spin manifold of dimension $n\ge5$ and $W=W_0\cup(D^2\times D^{n-2})$ obtained
by attaching a $2$-handle along a framed circle $(\gamma,f)$ in $\partial W_0$. A spin
structure on $W_0$ extends over $W$ iff the spin structure it induces on $\gamma$ via $f$ is
the bounding one. Changing $f$ by the generator of $\pi_1(SO(n-2))=\Z_2$ switches the
induced spin structure. \textup{(}For $n=4$ the group $\pi_1(SO(2))$ is $\Z$, and the parity
of the change of framing decides; only $n=5$ is used below.\textup{)}
\end{fact}

\begin{definition}\label{def:Xk}
Fix $k\ge1$. Let $W_0=S^1\times D^4$ with core circle $c$, and let
$\gamma\subset\partial W_0=S^1\times S^3$ be an embedded circle homotopic to $2^k\cdot c$. For
each of its two framings $f$ let $W_{k,f}=W_0\cup_{\gamma,f}(D^2\times D^3)$ and
$X_{k,f}=\partial W_{k,f}$, a closed oriented smooth four-manifold.
\end{definition}

\begin{lemma}\label{lem:Xk}
Let $W=W_{k,f}$, $X=X_{k,f}$ and $i\colon X\to W$ the inclusion.
\begin{enumerate}
\item $W$ is homotopy equivalent to $S^1\cup_{2^k}D^2$; so $\pi_1(W)=\Z_{2^k}$, $\chi(W)=1$,
$H^2(W;\Z_2)\cong\Z_2$ and $H_3(W;\Z_2)=0$.
\item $\pi_1(X)\cong\Z_{2^k}$, $\chi(X)=2$, and $H^*(X;\Z)=(\Z,0,\Z_{2^k},\Z_{2^k},\Z)$. So
$b_1=b_2=0$, $L=0$, $T\cong\Z_{2^k}$, $r=1$, $h=2$, $\sigma=0$.
\item Exactly one of the two framings, $f_0$, makes $W$ spin; for the other, $f_1$,
$w_2(W)\ne0$.
\item $w_2(X)=i^*w_2(W)$ and $i^*\colon H^2(W;\Z_2)\to H^2(X;\Z_2)$ is injective. Hence $X$
is spin iff $W$ is.
\end{enumerate}
\end{lemma}

\begin{proof}
(a) The handle retracts onto its core disc union the attaching region, and $\gamma$ becomes
a map $S^1\to S^1$ of degree $2^k$. (b) Dually, $W$ is obtained from $X\times[0,1]$ by
attaching handles of index $\ge3$, which do not change $\pi_1$. The double of $W$ is a closed
five-manifold, so $0=2\chi(W)-\chi(X)$. Then $b_1=b_3=0$ and $b_2=\chi-2=0$, and
$H^2(X;\Z)\cong\Ext(H_1(X),\Z)\cong\Z_{2^k}$. (c) By Fact~\ref{fact:handle}, for a given
spin structure on $W_0$ exactly one framing extends it; changing the spin structure on
$W_0$ by $u\in H^1(W_0;\Z_2)$ changes the induced structure on $\gamma$ by
$\langle u,[\gamma]\rangle=2^k\langle u,[c]\rangle\equiv0$. So the framing does not depend
on the spin structure of $W_0$. (d) $TW|_X=TX\oplus\underline{\R}$, and
$H^2(W,X;\Z_2)\cong H_3(W;\Z_2)=0$ by Lefschetz duality.
\end{proof}

\begin{theorem}[every height occurs]\label{thm:heights}
For $k\ge1$ let $X_k=X_{k,f_1}$ and $X_k^{\mathrm{sp}}=X_{k,f_0}$. Then $X_k$ and
$X_k^{\mathrm{sp}}$ are rational homology four-spheres with $\pi_1=\Z_{2^k}$ and
$T=\Z_{2^k}$; $X_k^{\mathrm{sp}}$ is spin; $X_k$ is not spin but its universal cover is; and
\[
\hgt(X_k)=k,\qquad\hgt(X_k^{\mathrm{sp}})=0,\qquad
\tau(X_k)\cong M_1^1,\qquad\tau(X_k^{\mathrm{sp}})\cong M_1^0\quad\text{for every }k.
\]
So $\hgt$ takes every value in $\{0,1,2,\dots\}\cup\{\infty\}$
\textup{(}$\hgt(\CP^2)=\infty$\textup{)}, and the mod-$2$ torsion form does not see $k$.
\end{theorem}

\begin{proof}
Lemma~\ref{lem:Xk} and Proposition~\ref{prop:htcrit} ($L=0$ is even) give everything except
the universal cover: $w_2(\Xt_k)$ is the reduction of the pull-back of a torsion class, and
$H^2(\Xt_k;\Z)$ is torsion free. The torsion forms follow from Theorem~\ref{thm:tau}.
\end{proof}

\begin{remark}[prior art]\label{rem:HK}
For finite cyclic $\pi_1$ of even order, the $w_2$-types of Hambleton and Kreck
\cite{HK88,HKcorr,HK93} are: type~II iff $\hgt=0$, type~III iff $1\le\hgt<\infty$, type~I iff
$\hgt=\infty$; and a type~III manifold with $\pi_1=\Z_n$ has $\hgt=v_2(n)$ by
Proposition~\ref{prop:htcrit}. The existence of type~III rational homology spheres with
$\pi_1=\Z_n$ is part of their classification \cite{HK93}, see \cite[Sec.~2]{SWW}. That
classification is a classification up to homeomorphism, for finite cyclic fundamental
group, and by it $X_k$ and $X_k^{\mathrm{sp}}$ are homeomorphic to the smooth type~III and
type~II rational homology spheres; for $k=1$ these are $S(3\gamma)$ and
$S(\gamma\oplus\underline{\R}^2)$ over $\RP^2$. So the construction is an explicit model of
known manifolds, and for finite cyclic $\pi_1$ the height carries no information beyond
$(\pi_1,\text{type})$. More generally, whenever the $2$-primary part of $T$ is cyclic, the
height is determined by $T$, the parity of $L$ and whether $X$ is spin
\textup{(}Proposition~\ref{prop:htcrit}\textup{)}. It carries additional information only
when the $2$-primary part of $T$ is not cyclic, as in Corollary~\ref{cor:Y}.

The spin manifold $X_k^{\mathrm{sp}}$ is the spun lens space. For a lens space $M$ with
$\pi_1=\Z_{2^k}$ let $M^\circ$ be the complement of an open ball; the spin of $M$ is
$\partial(M^\circ\times D^2)=(M^\circ\times S^1)\cup(S^2\times D^2)$. A Heegaard splitting of
genus one gives $M^\circ$ a handle decomposition with one handle of each index $0,1,2$, so
$M^\circ\times D^2$ is $S^1\times D^4$ with a $2$-handle attached along a circle homotopic to
$2^kc$. In the four-manifold $S^1\times S^3$ homotopic embedded circles are isotopic, and
$M^\circ\times D^2$ is parallelisable, hence spin; so $M^\circ\times D^2=W_{k,f_0}$ and the
spin of $M$ is $X_k^{\mathrm{sp}}$, for every lens space with this fundamental group. The
manifold $X_k$ is not spin, so it is not the spin of a three-manifold.
\end{remark}

\begin{corollary}\label{cor:Xk}
For $N$ even, $Z_{N,p}(X_k)=\eps\,N\gcd(2^k,g)$ with $\eps=0$ iff $v_2(p)=v_2(N)\le k$. For
odd $N$, $\Zodd_{N,a}(X_k)=N$ for all $a$.
\end{corollary}

\begin{example}[$k=2$]\label{ex:X2}
For $X_2$ \textup{(}$T=\Z_4$, $\hgt=2$\textup{)} the values of $Z_{N,p}$ are
\begin{center}
\begin{tabular}{lcccc}
\toprule
 & $p$ odd & $v_2(p)=1$ & $v_2(p)=2$ & $v_2(p)\ge3$\\
\midrule
$N=2$ & $2$ & $0$ & $4$ & $4$\\
$N=4$ & $4$ & $8$ & $0$ & $16$\\
$N=8$ & $8$ & $16$ & $32$ & $32$\\
\bottomrule
\end{tabular}
\end{center}
Two entries by hand, using only Lemmas~\ref{lem:natural} and \ref{lem:imred}. For
$N=p=4$ the weight is $(-1)^{\langle w_2\cup\red_2x,[X]\rangle}$, and
$\im(\red_2)=\beta_2^{-1}(2T'[4])=\beta_2^{-1}(T'[2])=H$; since $w_2\ne0$ the character is
non-trivial and $Z_{4,4}=0$. For $N=p=8$, $\im(\red_2)=\beta_2^{-1}(4T'[8])=R^\perp=R=
\{0,w_2\}$ and $b(w_2,w_2)=0$, so the character is trivial, the sum is
$|H^2(X;\Z_8)|=16$, and $Z_{8,8}=\frac84\cdot16=32$.
\end{example}

\begin{corollary}[the degenerate levels see strictly more]\label{cor:Y}
Let $Y_1=X_2\#X_1^{\mathrm{sp}}$ and $Y_2=X_2^{\mathrm{sp}}\#X_1$. Then $Y_1$ and $Y_2$ have
the same fundamental group $\Z_4*\Z_2$, the same $b_1=b_2=0$, $\sigma=0$,
$T\cong\Z_4\oplus\Z_2$, both are non-spin, and $\tau\cong M_2^1$ for both; hence the same
$Z_{2,p}$ for all $p$, the same $\Zodd_{N,a}$, and the same $Z_{N,p}$ whenever
$v_2(p)\neq v_2(N)$. But $\hgt(Y_1)=2$, $\hgt(Y_2)=1$, and
\[
Z_{4,4}(Y_1)=0\ne Z_{4,4}(Y_2)=4\cdot|T/4T|=32.
\]
More precisely $Z_{N,p}(Y_1)=Z_{N,p}(Y_2)$ unless $v_2(p)=v_2(N)=2$. Since the height is a
homotopy invariant, $Y_1$ and $Y_2$ are not homotopy equivalent.
\end{corollary}

\begin{proof}
By Proposition~\ref{prop:sum}, both have the stated invariants with
$T=\Z_4\langle t_4\rangle\oplus\Z_2\langle t_2\rangle$, and $w_2(Y_1)=\rho_2(t_4)$,
$w_2(Y_2)=\rho_2(t_2)$. Since $\rho_2(T[2])=\{0,\rho_2(t_2)\}$, $\hgt(Y_1)=2$ and
$\hgt(Y_2)=1$. In Theorem~\ref{thm:main} everything except $\eps$ agrees, and for
$v_2(p)=v_2(N)=j$, $\eps(Y)=0$ iff $\hgt(Y)\ge j$; these differ exactly for $j=2$.
\end{proof}

\subsection{Connected sums and products with a circle}\label{sec:sums}

\begin{proposition}[connected sums]\label{prop:sum}
Let $A$, $B$ be closed connected oriented four-manifolds and $X=A\#B$.
\begin{enumerate}
\item The collapse maps $q_A\colon X\to A$, $q_B\colon X\to B$ have degree one and induce
isomorphisms $H^k(A;C)\oplus H^k(B;C)\to H^k(X;C)$ for $k=1,2,3$ and every coefficient
group. Under them $H^2(X;\Z_N)=H^2(A;\Z_N)\perp H^2(B;\Z_N)$, $\Pq$ is additive,
$R_N(X)=R_N(A)\oplus R_N(B)$ and $w_2(X)=(w_2(A),w_2(B))$. So torsion forms add.
\item $b_1$, $b_2$, $\sigma$, $T$ and $L$ are additive, and $\chi(X)=\chi(A)+\chi(B)-2$.
\item $\hgt(X)=\max(\hgt(A),\hgt(B))$.
\item $Z_{N,p}(X)=\frac1NZ_{N,p}(A)\,Z_{N,p}(B)$ for $N$ even, and likewise for
$\Zodd_{N,a}$.
\end{enumerate}
\end{proposition}

\begin{proof}
(a) Restriction $H^k(A;C)\to H^k(A^\circ;C)$ to the complement of a ball is an isomorphism
for $k\le3$, and the Mayer--Vietoris sequence of $X=A^\circ\cup_{S^3}B^\circ$ gives the
isomorphism. Products of classes from $A$ and from $B$ vanish because $(q_A,q_B)$ maps $X$
into $A\vee B$; $\Pq$ is natural and $q_A$ has degree one; the tangent bundle of $X$
restricts to that of $A^\circ$. (b), (c) follow, and (d) follows from
$G_X(p)=G_A(p)G_B(p)$ and $|H^1(X;\Z_N)|=|H^1(A;\Z_N)|\,|H^1(B;\Z_N)|$.
\end{proof}

\begin{proposition}[products with a circle]\label{prop:circle}
Let $M$ be a closed connected oriented three-manifold, $\beta=b_1(M)$,
$T_M=\Tors H_1(M;\Z)$ and $X=S^1\times M$. Then $b_1=\beta+1$, $b_2=2\beta$,
$\chi=\sigma=0$, $T\cong T_M$, $L\cong U^\beta$, $X$ is spin, and for every even $N$ and
every $p$
\[
Z_{N,p}(S^1\times M)=g^\beta\,|T_M/gT_M|=|H^1(M;\Z_g)|=|H^2(M;\Z_g)|.
\]
For odd $N$ the same holds for $\Zodd_{N,a}$ with $g=\gcd(a,N)$.
\end{proposition}

\begin{proof}
By the K\"unneth formula $H^2(X;\Z)=\mathrm{pr}^*H^2(M;\Z)\oplus\theta\times H^1(M;\Z)$ with
both summands isotropic, so $L\cong U^\beta$ by unimodularity. $M$ is parallelisable, so $X$
is spin and $\eps\equiv1$. $G_U(p)=\sum_{x_1,x_2\in\Z_N}\ee(px_1x_2/N)=Ng$, so
$G_L(p)=(Ng)^\beta$, and Theorem~\ref{thm:main} gives
$N^{-\beta}|T_M/gT_M|(Ng)^\beta$. Finally $|H^1(M;\Z_g)|=|\Hom(\Z^\beta\oplus T_M,\Z_g)|$.
\end{proof}

In a topological field theory the partition function on $S^1\times M$ is the dimension of
the state space of $M$. Proposition~\ref{prop:circle} says that for the $\Z_N$ two-form
theory at label $p$ this is the number of flux sectors of a $\Z_g$ two-form field on $M$, as
Corollary~\ref{cor:product} predicts. It is a test of the normalisation in
Definition~\ref{def:Z}: with any other power of $N$ in the prefactor the values would not be
$1$ at the invertible levels. For instance $Z_{N,p}(T^4)=g^3$,
$Z_{N,p}(S^1\times L(n,1))=\gcd(n,g)$, $Z_{N,p}(S^1\times S^3/Q_8)=\gcd(2,g)^2$, and
$Z_{N,p}(S^1\times\Sigma)=1$ for the Poincar\'e sphere $\Sigma$. The manifolds
$S^1\times L(4,1)$ and $S^1\times S^3/Q_8$ have the same $b_1$, $b_2$, $\sigma$ and $|T|$
and are separated by the levels with $g=2$.

\begin{example}[$S^1\times L(4,1)$ at $N=4$ from the axioms]\label{ex:L41}
Here $b_2=0$, $T=\Z_4$, $X$ is spin, $H_4=M_4$ has order $16$, and $R_4\cong\Z_4$ is a
Lagrangian and a direct summand. Choose generators $y$ of $R_4$ and $s$ of a complement with
$b_4(s,y)=1$. Then $\Pq(y)=0$, and $\Pq(s)\equiv b_4(s,s)\equiv\langle w_2\cup\red_2s,[X]
\rangle=0\pmod2$, say $\Pq(s)=2c'$. For $s'=s-c'y$ we get $\Pq(s')=0$ and
$\Pq(b_1s'+b_2y)=2b_1b_2\in\Z_8$. So
$G_X(p)=\sum_{b_1,b_2\in\Z_4}i^{pb_1b_2}=4\gcd(p,4)$ and $Z_{4,p}=\gcd(p,4)=|T/gT|$, as
Theorem~\ref{thm:main} predicts. The distribution of $\Pq$ on $(0,2,4,6)$ is $(8,2,4,2)$,
which agrees with the cochain-level computation below and, after the change of basis
$s=s'+2y$, with the formula $b_1(2b_2+rb_1)$ of \cite{DJL} for $L(r,1)\times S^1$.
\end{example}

\subsection{Examples and an independent check}\label{sec:examples}

\begin{example}[the Enriques surface]\label{ex:enriques}
$b_1=0$, $b_2=10$, $\sigma=-8$, $T=\Z_2$, $L$ even, $w_2=\rho_2(K_X)\ne0$, so $\hgt=1$. For
$N=4$: $Z_{4,p}=4^{\chi/2}=2^{12}$ for $p$ odd; $Z_{4,2}=Z_{4,6}=4\cdot|T/2T|\cdot2^{15}=2^{18}$
\textup{(}Case~A, $G_L=2^{10}\cdot2^5$\textup{)}; $Z_{4,0}=4\cdot2\cdot4^{10}=2^{23}$; and
$Z_{4,4}=2^{23}$ \textup{(}Case~C with $\eps=1$\textup{)}. For $N=2$, $Z_{2,2}=0$. For $N=6$:
$Z_{6,2}=Z_{6,6}=Z_{6,10}=0$ \textup{(}Case~C, $\rho_2(T[3])=0$\textup{)}, while
$Z_{6,4}=2^{12}3^6$ and $Z_{6,3}=2^63^{11}$. So the Enriques surface admits a Spin-$\Z_4$
structure but no Spin-$\Z_2$ or Spin-$\Z_6$ structure.
\end{example}

\begin{example}[the Enriques surface at $N=4$, step by step]\label{ex:enriques4}
We follow the proof of Theorem~\ref{thm:main} for the Enriques surface and $N=4$, level by
level. The data are $b_1=0$, $b_2=10$, $\sigma=-8$, $T=T'=\Z_2$, $w_2=\tb=\rho_2(K_X)$.

\emph{Step 0: sizes.} $|H^1(X;\Z_4)|=4^{b_1}|T/4T|=2$, so the prefactor is $N/|H^1|=2$;
$|H_4|=4^{10}\cdot2^2=2^{22}$; $|R_4|=2$ and $|R_4^\perp|=4^{10}\cdot2=2^{21}$.

\emph{Step 1: $p=1$ \textup{(}$g=1$, $N_1=4$\textup{)}.} $S_1=\beta_4^{-1}(T'[1])=R_4^\perp$
and $K=0$. Every $x\in S_1$ is $\rho_4(\hat l+t)$ with $\hat l\in\Lt/4\Lt$ and
$t\in T/4T=\Z_2$, and $\Pq(x)=\hat l^2\bmod8$. So
\[
G_X(1)=2\sum_{\hat l\in L/4L}e^{\pi i\hat l^2/4}=2\,G_L(1)=2\cdot4^{5}\varphi(1,4)^{-8}
=2\cdot2^{10}\cdot e^{-2\pi i}=2^{11},
\]
and $Z_{4,1}=2\cdot2^{11}=2^{12}=4^{\chi/2}$.

\emph{Step 2: $p=2$ \textup{(}$g=2$, $N_1=2$, $p_1=1$: Case~A\textup{)}.}
$S_2=\beta_4^{-1}(T'[2])=H_4$, since $T'[2]=T'$. The reduction $\red\colon H_4\to H_2$ has
image $R^\perp$, of order $2^{11}$, hence kernel $K$ of order $2^{22}/2^{11}=2^{11}$
\textup{(}Lemma~\ref{lem:redmap}(c): $g^{b_2}|T/4T|\,|T/2T|/|T/2T|=2^{10}\cdot2$\textup{)}.
The weight is $\Theta_2(x)=\ee(\Pq_4(x)/4)=i^{\Pq_4(x)}$, and by coefficient naturality
$\Pq_4(x)\equiv\Pq_2(\red x)\pmod4$. So
\[
G_X(2)=|K|\sum_{y\in R^\perp}i^{\Pq_2(y)}=2^{11}\cdot(1056-992)=2^{11}\cdot2^6=2^{17},
\]
where we used that $R^\perp$ consists of the classes with $\Pq_2$ even and the count of
Example~\ref{ex:countbyhand}. The formula of the theorem gives the same:
$|T/4T|\,|T/2T|\,G_L(2)=2\cdot2\cdot2^{15}$ \textup{(}Example~\ref{ex:gaussbyhand}\textup{)}.
Hence $Z_{4,2}=2^{18}$.

\emph{Step 3: $p=4$ \textup{(}$g=4$, $N_1=1$, $p_1=1$: Case~C\textup{)}.} Now
$\Theta_4(x)=\ee(4\Pq_4(x)/8)=(-1)^{\Pq_4(x)}=(-1)^{\langle w_2\cup\red_2x,[X]\rangle}$,
$S_4=K=H_4$, and everything depends on whether this character is trivial. By
Lemma~\ref{lem:imred}(a), $\red_2(H_4)=\beta_2^{-1}(2\,T'[4])=\beta_2^{-1}(0)=R^\perp$,
because $T'[4]=\Z_2$ is killed by $2$. Since $w_2=\tb\in R=(R^\perp)^\perp$, the character is
trivial, $\eps_X(4,4)=1$, $G_X(4)=|H_4|=2^{22}$ and $Z_{4,4}=2^{23}$. In the notation of the
theorem: $w_2\in\rho_2(T[N/2])=\rho_2(T[2])=R$.

\emph{Step 4: the same level for $N=2$ and $N=6$.} For $N=2$, $p=2$ the weight is
$(-1)^{\Pq_2(x)}=(-1)^{b(x,\tb)}$ on $H_2$, a non-trivial character, so $Z_{2,2}=0$: now
$\rho_2(T[N/2])=\rho_2(T[1])=0\not\ni\tb$. For $N=6$, $p=2$: $g=2$,
$K=\iota_*H^2(X;\Z_2)$ and $\red_2(K)=H_2$, on which $b(\cdot,\tb)$ is non-trivial; so
$Z_{6,2}=0$, and $\rho_2(T[3])=0$.

\emph{Step 5: summary.}
\begin{center}
\begin{tabular}{lllll}
\toprule
$p\bmod8$ & $0$ & $1,3,5,7$ & $2,6$ & $4$\\
\midrule
case & B & A & A & C, $\eps=1$\\
$Z_{4,p}(X)$ & $2^{23}$ & $2^{12}$ & $2^{18}$ & $2^{23}$\\
\bottomrule
\end{tabular}
\end{center}
The value at $p=4$ equals the value at $p=0$: on the Enriques surface the labels $p$ and
$p+4$ of the $SU(4)/\Z_4$ theory define the same weights, because a Spin-$\Z_4$ structure
exists (Proposition~\xr{IV}{3.1}(c)).
\end{example}

\begin{example}[$S(3\gamma)=(S^2\times S^2)/\Z_2$]\label{ex:S3gamma}
Let $\Z_2$ act by the antipodal map on both factors. $X$ is the sphere bundle of $3\gamma$
over $\RP^2$, so $\pi_1=\Z_2$, $\chi=2$, $b_1=b_2=0$, $T=\Z_2$. Since
$TX\oplus\underline{\R}=p^*(T\RP^2\oplus3\gamma)$ has total Stiefel--Whitney class
$p^*(1+a)^6=p^*(1+a^2)$ and $p^*$ is injective on $H^2(\,\cdot\,;\Z_2)$,
$w_2(X)\neq0$ and $\hgt(X)=1$. Theorem~\ref{thm:main} gives $Z_{N,p}=\eps N|T/gT|$: for
$N=4$ the values are $4$ \textup{(}$p$ odd\textup{)} and $8$ \textup{(}$p$ even\textup{)};
for $N=6$, $Z_{6,1}=Z_{6,3}=6$, $Z_{6,0}=Z_{6,4}=12$ and $Z_{6,2}=Z_{6,6}=0$.
\end{example}

\medskip\noindent\textbf{Independent check at cochain level.} The proof of
Theorem~\ref{thm:main} rests on Fact~\ref{fact:pont}. As a test that does not use any result
of this series, a program (Appendix~\ref{app:checks}) builds ordered $\Delta$-complexes for
$S(3\gamma)$ \textup{(}$192$ four-simplices\textup{)} and $S^1\times L(4,1)$
\textup{(}$48$ four-simplices\textup{)}, computes $H^2(X;\Z_N)$ by Smith normal form, and
evaluates $\Pq_N$ by the cochain formula with Steenrod's cup-one product, checking
independence of the representative and of the lift. The values with multiplicities are
\begin{center}
\begin{tabular}{lll}
\toprule
$X$ & $N$ & values of $\Pq_N$\\
\midrule
$S(3\gamma)$ & $2,4,6,8$ & $\{0,0,1,3\}$, $\{0,0,0,4\}$, $\{0,0,3,9\}$, $\{0,0,0,8\}$\\
$S^1\times L(4,1)$ & $4$ & $0^{\times8},2^{\times2},4^{\times4},6^{\times2}$\\
$S^1\times L(4,1)$ & $8$ & $0^{\times8},4^{\times2},8^{\times4},12^{\times2}$\\
\bottomrule
\end{tabular}
\end{center}
All Gauss sums $G_X(p)$, $p\in\Z_{2N}$, $N\in\{2,4,6,8\}$, agree with
Theorem~\ref{thm:main}; for instance for $S(3\gamma)$, $N=6$, $p=2$ the sum is
$1+1+e^{\pi i}+e^{3\pi i}=0$. A second script checks Lemmas~\ref{lem:natural},
\ref{lem:redmap} and \ref{lem:imred} class by class, and all Gauss sums in exact cyclotomic
arithmetic, on these complexes, on $S^1\times L(8,1)$, $S^1\times L(8,3)$,
$S^1\times L(9,1)$ and on connected sums with mixed torsion. The branch $\eps=0$ is
exercised by $S(3\gamma)$ at $N\in\{2,6\}$. Manifolds of height $\ge2$ are not triangulated
there; for them the verification is Example~\ref{ex:X2}.

\section{Open problems and limitations}\label{sec:openI}

\begin{question}[normal forms]\label{q:normal}
Theorem~\ref{thm:main} computes every Gauss sum without a normal form. Classify the triples
$(M_N,\Pq,R_N)$ that arise from four-manifolds, extending Lemma~\ref{lem:metabolic} to
$2$-primary torsion, in the spirit of \cite{Wall,KirbyTaylor,DM}.
Proposition~\ref{prop:complement} gives the first constraint on the pairing beyond the
filtration.
\end{question}

\begin{question}[geography of heights]\label{q:heights}
Which heights occur among complex surfaces, or among four-manifolds with a given non-cyclic
fundamental group, where $\hgt$ is not determined by the $w_2$-type? The manifold
$X_k^{\mathrm{sp}}$ is a spun lens space and $X_k$ is not a spun three-manifold
\textup{(}Remark~\ref{rem:HK}\textup{)}; is $X_k$ a twist-spun lens space? Theorem~\ref{thm:spinZN} suggests
that the natural home of the degenerate levels is the bordism of Spin-$\Z_N$ manifolds
\cite{GEM}.
\end{question}

\medskip\noindent\textbf{Limitations.} The statements about novelty are made to the best of the author's knowledge (Section~\ref{sec:prior}); a search of the arXiv and citation chasing were carried out in November and December 2026.

\section*{Acknowledgements}
\addcontentsline{toc}{section}{Acknowledgements}
The author started this work a few years ago by asking to what extent the higher cohomology
of background spaces affects the quantum field theories on them. From this question grew the
(unpublished) series of preprints \emph{Towers, torsion and monodromy in gauge theory}, from
which the present series of preprints was derived. The AI systems Claude Opus 5.5 (Anthropic)
and ChatGPT Sol 6.1 (OpenAI) were used heavily in the investigation. Quite frankly, without
them the author would not have achieved the results in these papers. The validation code used
to validate the formulas and theorems in the papers was written entirely with the help of
Claude Opus 5.5.

\appendix
\section{Computer checks}\label{app:checks}

The proofs do not depend on computation. The statements of this paper that can be tested on finite
data were tested with the Python package \texttt{torsion-validation}, which accompanies the series and
records for every check the statements it tests. In particular:
\begin{itemize}
\item \emph{Cochain level} (independent of the results of this paper). Ordered $\Delta$-complexes are
built for $S(3\gamma)$ ($192$ four-simplices), $S^1\times L(n,q)$ for
$(n,q)\in\{(3,1),(4,1),(8,1),(8,3),(9,1)\}$ ($48$ four-simplices for $L(4,1)$), $S^1\times\RP^3$, and
connected sums with torsion $\Z_2^2$, $\Z_2\oplus\Z_4$, $\Z_2\oplus\Z_8$, $\Z_4\oplus\Z_8$,
$\Z_2\oplus\Z_9$. The groups $H^k(X;\Z_N)$ are computed with explicit representatives by Smith normal
form over $\Z_N$, $\Pq_N$ by the cochain formula of Fact~\ref{fact:pont} with Steenrod's cup-one
product, $w_2$ as the Wu class, and the torsion classes and Bocksteins from the coefficient sequences.
On these complexes Lemma~\ref{lem:natural}, Theorem~\ref{thm:lagr}, Lemma~\ref{lem:split},
Theorem~\ref{thm:lift}, Lemmas~\ref{lem:reduction}, \ref{lem:redmap}, \ref{lem:imred},
\ref{lem:metodd} and Propositions~\ref{prop:complement}, \ref{prop:twist}, \ref{prop:circle},
\ref{prop:sum} are verified class by class, and all Gauss sums $G_X(p)$, $p\in\Z_{2N}$,
$N\in\{2,4,6,8,12,16\}$, and the odd sums for $N\in\{3,5,9,15,27\}$, are compared in exact cyclotomic
arithmetic with Theorems~\ref{thm:main} and \ref{thm:odd}.
\item \emph{Kirby diagrams} (using the handle formula of Paper~II). State sums over handle $2$-cycles
of $S^1\times S^3$, $\CP^2$, $\CPb$, $S^2\times S^2$, $T^2\times S^2$, the manifolds $X_{k,f}$ of
Definition~\ref{def:Xk} for $k\le6$ and connected sums confirm Theorems~\ref{thm:main},
\ref{thm:odd}, \ref{thm:heights}, Corollaries~\ref{cor:Xk}, \ref{cor:ht}, \ref{cor:Y} (for all $(N,p)$
with $N\le32$) and Example~\ref{ex:X2}. The distribution of $\Pq_N$ obtained from the diagram of
$X_{1,1}$ agrees with the one computed on the triangulation of $S(3\gamma)$.
\item \emph{Enumeration.} Fact~\ref{fact:phi} for all even $N\le60$; Lemmas~\ref{lem:latticegauss} and
\ref{lem:latticegaussodd} by direct summation for small lattices and $E_8$; Fact~\ref{fact:brown},
Lemma~\ref{lem:metabolic} and Theorem~\ref{thm:marked} by exhaustive enumeration and isometry search
in small dimensions; Proposition~\ref{prop:abstract} and Lemma~\ref{lem:translate}; the Enriques model
on all $4096$ classes; Theorem~\ref{thm:U2}(d) for $r\le2$; the reconstruction of
Theorem~\ref{thm:complete} on random invariants.
\end{itemize}

The package was written with the help of Claude Opus 5.5; the package, its documentation and the table from statements to checks are available upon request. The command \texttt{tcv run --full} reproduces all checks.

\end{document}